\documentclass{amsart}
\usepackage{amsaddr}
\usepackage{amssymb}
\usepackage[expansion=false]{microtype}
\usepackage[hidelinks]{hyperref}
\hypersetup{pdftitle={C1-cofinite modules for principal W-algebras at irrational levels},
  pdfauthor={Yang Shen}}

\newtheorem{theorem}{Theorem}[section]
\newtheorem{proposition}[theorem]{Proposition}
\newtheorem{corollary}[theorem]{Corollary}
\newtheorem{lemma}[theorem]{Lemma}
\theoremstyle{definition}
\newtheorem{example}[theorem]{Example}
\numberwithin{equation}{section}
\newcommand{\C}{\mathbb C}
\newcommand{\Q}{\mathbb Q}
\newcommand{\Z}{\mathbb Z}
\newcommand{\lieDual}{{}^{L}\g}
\newcommand{\g}{\mathfrak g}
\newcommand{\h}{\mathfrak h}
\newcommand{\salg}{\mathfrak g_{\Phi}}
\newcommand{\W}{\mathcal W}
\newcommand{\cmu}{\check\mu}
\newcommand{\cP}{\check P}
\newcommand{\cE}{\check E}
\newcommand{\bmu}{\cmu+\rho^\vee}
\newcommand{\pair}[2]{\langle #1,#2\rangle}
\DeclareMathOperator{\gr}{gr}
\DeclareMathOperator{\htg}{ht}
\DeclareMathOperator{\ch}{ch}
\DeclareMathOperator{\wt}{wt}
\newcommand{\arx}[1]{\href{https://arxiv.org/abs/#1}{arXiv:#1}}

\title[$C_1$-cofinite modules for principal $W$-algebras]%
  {$C_1$-cofinite modules for principal $W$-algebras\\ at irrational levels}
\author{Yang Shen}
\address{School of Mathematical Sciences, Tongji University\\
1239 Siping Road, Shanghai 200092, China}
\email{2411837@tongji.edu.cn}
\subjclass[2020]{17B69, 17B67}
\keywords{Principal $W$-algebra, $C_1$-cofiniteness, highest weight module,
Li filtration, character formula}

\begin{document}
\begin{abstract}
Let $\W$ be the principal $W$-algebra of a complex simple Lie algebra
at level $k\in\C\setminus\Q$. We prove that a simple highest weight
$\W$-module is $C_1$-cofinite if and only if it is an Arakawa--Frenkel
module $T_{\lambda,\cmu}$. This proves Conjecture~2.32 of Arakawa and Li.
For arbitrary central characters, we show that boundedness of the
normalized character ratio to the vacuum as $q\uparrow1$ already
forces this form. The key estimate uses the Levi subalgebra of roots
of degree zero. For $T=T_{\lambda,\cmu}$ we prove that $\gr^F T$
is free over $\gr^F\W$ for the Li filtration and identify the ratio
with the Hilbert series of $T/C_1(T)$. A limit formula recovers the
quotient dimension for every lower-bounded generalized module.
\end{abstract}
\maketitle

\section*{Acknowledgments}
The author has been informed that Hao Li, one of the authors of
\cite{AL}, had independently obtained a proof of Conjecture~2.32
before the first version of this paper was submitted to arXiv.

\section{Introduction}

Let $\g$ be a finite-dimensional complex simple Lie algebra of rank $r$,
and let $\W=\W^k(\g)$ be its principal $W$-algebra at level
$k\in\C\setminus\Q$. For a module $M$ over a vertex operator algebra $V$
we use the convention
\[
 Y_M(u,z)=\sum_{j\in\Z}u_j z^{-j-1},\qquad
 C_1(M)=\operatorname{span}\{u_{-1}m\mid u\in V_{>0},\ m\in M\}.
\]
We call $M$ \emph{$C_1$-cofinite} if $\dim M/C_1(M)<\infty$.

The Zhu algebra of $\W$ is $Z(U(\g))$ \cite[Theorem~4.16.3(ii)]{Ara}.
Its characters $\gamma$ parametrize the simple highest weight modules
$L(\gamma)$. Arakawa and Frenkel \cite[Theorems~2.2 and~2.3]{AF}
constructed a family $T_{\lambda,\cmu}$ of such modules indexed by
dominant integral weights and coweights. Creutzig, Dhillon and Nakatsuka
\cite[Proposition~4.1 and Theorem~4.6]{CDN} obtained $C_1$-cofiniteness
in simply laced types. Arakawa and Li proved it in all types and
established the converse for a class of central characters that
includes every character in rank one
\cite[Theorems~2.30 and~2.36, Corollary~2.37]{AL}.
Theorem~\ref{thm:main} proves their conjecture \cite[Conjecture~2.32]{AL}
by giving a character criterion valid for every central character.

For an ordinary module $M$ with weights in $h+\Z_{\geq 0}$ and
$M_h\ne0$, the $L(0)$-eigenspaces are finite dimensional and
span $M$. Set
\begin{equation}\label{eq:Z}
 Z_M(q)=\sum_{j\geq 0}\dim M_{h+j}\,q^j .
\end{equation}
We use $h=0$ for $\W$. All the series in the following theorem converge
for $0<q<1$. Write $E_\lambda$ and $\cE_{\cmu}$ for the simple
finite-dimensional modules of $\g$ and its Langlands dual $\lieDual$ with highest weights
$\lambda$ and $\cmu$, respectively.

\begin{theorem}\label{thm:main}
Let $\g$ be a finite-dimensional complex simple Lie algebra,
$k\in\C\setminus\Q$, and $L(\gamma)$ the simple highest weight
$\W^k(\g)$-module with central character $\gamma$. The following
conditions are equivalent.
\begin{enumerate}
\item[\rm (i)] $L(\gamma)$ is $C_1$-cofinite.
\item[\rm (ii)] $Z_{L(\gamma)}(q)/Z_{\W^k(\g)}(q)$ is bounded as $q\uparrow1$.
\item[\rm (iii)] $L(\gamma)\cong T_{\lambda,\cmu}$ for a dominant integral
weight $\lambda$ and a dominant integral coweight $\cmu$ of $\g$.
\end{enumerate}
The pair in {\rm (iii)} is unique. For this pair,
\begin{equation}\label{eq:dimension}
 \dim\frac{T_{\lambda,\cmu}}{C_1(T_{\lambda,\cmu})}
 =\lim_{q\uparrow1}\frac{Z_{T_{\lambda,\cmu}}(q)}{Z_{\W^k(\g)}(q)}
 =\dim E_\lambda\,\dim\cE_{\cmu}.
\end{equation}
For every other simple highest weight module the ratio tends to $+\infty$.
\end{theorem}

\noindent\emph{The converse for arbitrary central characters.}
The Li filtration gives (i) $\Rightarrow$ (ii). To prove
(ii) $\Rightarrow$ (iii), we use minus Drinfeld--Sokolov reduction
and the Kashiwara--Tanisaki character formula to express the numerator
in terms of an auxiliary highest weight module $X$ for the integral
root system $\Phi$ (Proposition~\ref{prop:numerator}). Roots of
degree zero can give infinite coefficients upon specialization.
We keep a second variable until the Verma denominator cancels their
contribution. The Levi estimate in Lemma~\ref{lem:levi} then forces
$\Phi=\Delta$ and all positive roots to have positive degree whenever
the ratio is bounded.

A proper subsystem can force divergence even when it has full rank.
In Example~\ref{ex:B2} of type $B_2$, the integral roots form a subsystem
of type $A_1\times A_1$ and $X$ is one-dimensional. The two missing
positive roots account for the entire pole of $1/((1-q)(1-q^3))$.

\begin{corollary}\label{cor:cat}
For $\g$ and $k$ as in Theorem~\ref{thm:main}, the lower-bounded
$C_1$-cofinite generalized $\W^k(\g)$-modules are exactly the finite
direct sums of the $T_{\lambda,\cmu}$. Their category is semisimple
and ribbon, and the fusion rules are the tensor product rules for
$\g$ and $\lieDual$ in the two labels.
\end{corollary}
\begin{proof}
The description of objects and semisimplicity follow from
Theorem~\ref{thm:main} and \cite[Theorem~4.8(a)--(c)]{AL}.
The ribbon structure and fusion rules are given by
\cite[Theorems~6.2 and~6.3]{AL} for the resulting category.
\end{proof}

\noindent\emph{Further results.}
Arakawa and Frenkel computed the character of $T=T_{\lambda,\cmu}$
in \cite[(4.19)]{AF}. Theorem~\ref{thm:free} shows that $\gr^F T$
is free over $\gr^F\W$ and that $Z_T/Z_\W$ is the Hilbert series of
$T/C_1(T)$. Theorem~\ref{thm:ratioall} gives the corresponding limit
for every lower-bounded generalized module $M$, even when its weight
spaces are infinite dimensional. With $\mathcal Z_M$ as in
\eqref{eq:realseries}, the ratio $\mathcal Z_M/Z_\W$ tends to
$\dim M/C_1(M)$, possibly $+\infty$.

Theorems~\ref{thm:pole} and~\ref{thm:gap} determine the exact pole
order $|\Delta_+|-|\Phi_+|+\operatorname{GKdim}X$ and its least
positive value in each type. Appendices~\ref{app:graded}
and~\ref{sec:det} apply the graded quotient to fusion and braiding.
Appendices~\ref{sec:Zhu} and~\ref{sec:induced} determine the Zhu
bimodule fibers under the separation condition \eqref{eq:separate}
and give Verma filtrations for fusion with induced modules.

\section{The character bound}\label{sec:Li}

\begin{lemma}\label{lem:bound}
Let $V$ be a vertex operator algebra of CFT type and let $M$ be
an ordinary $V$-module graded as in \eqref{eq:Z}. Give all graded
subspaces and quotients the same relative grading. For any graded
complement $E$ of $C_1(M)$ the Li filtrations give a surjection
\begin{equation}\label{eq:free-map}
 (\gr^F V)\otimes_\C E\longrightarrow\gr^F M,\qquad
 f\otimes e\longmapsto f\,\sigma_0(e),
\end{equation}
where $\sigma_0(e)$ denotes the class in $M/F^1M$. Thus for
$0<q<1$ with $Z_V(q)<\infty$ and $\dim E<\infty$,
\begin{equation}\label{eq:bound}
 \frac{Z_M(q)}{Z_V(q)}\leq Z_E(q)\leq\dim E.
\end{equation}
Under these finiteness hypotheses, if $\gr^F V$ is a domain
and the ratio tends to $\dim E$ as
$q\uparrow1$, then \eqref{eq:free-map} is an isomorphism.
\end{lemma}
\begin{proof}
Recall that $F^pM$ is spanned by
$u^1_{-1-j_1}\cdots u^s_{-1-j_s}m$ with $j_i\geq0$ and
$\sum_i j_i\geq p$. Each mode raises grade by at least $j_i$,
so the filtration is finite in each grade and preserves the series.
The same holds for $V$.

By \cite[Lemma~4.2]{Li}, $\gr^F M$ is generated over $\gr^F V$
by $M/F^1M=M/C_2(M)$, where $C_2(M)$ is spanned by $u_{-2}m$.
As $u_{-2}=(L(-1)u)_{-1}$, we have $C_2(M)\subseteq C_1(M)$.
Multiplication in Li degree zero is induced by the $(-1)$-product.
Hence, with $R_V=V/C_2(V)$,
\[
 C_1(M)/C_2(M)=(R_V)_{>0}\,(M/C_2(M)).
\]
Induction on grade shows that $\sigma_0(E)$ generates $M/C_2(M)$
over $R_V$. This gives \eqref{eq:free-map} and \eqref{eq:bound}.
If the kernel is nonzero, take a nonzero homogeneous relation of
grade $d$. Since the source is free over the domain $\gr^F V$,
this relation generates a copy of $\gr^F V$ shifted by $d$ in
the kernel. The ratio is then at most $Z_E(q)-q^d$, contradicting
the stated limit.
\end{proof}

\section{The character numerator}\label{sec:numerator}

\subsection{Conventions}
Fix a Cartan subalgebra $\h$ of $\g$, a system of positive roots
$\Delta_+\subset\Delta$, and the Weyl group $W$. Denote the half-sums
of positive roots and positive coroots by $\rho$ and $\rho^\vee$.
Normalize the invariant form $(\,\cdot\,|\,\cdot\,)$ so that long
roots have squared length two. The induced identification
$\nu\colon\h\to\h^*$ satisfies
\begin{equation}\label{eq:length}
 \pair{\nu(b)}{\alpha^\vee}=\frac{2\pair{\alpha}{b}}{(\alpha|\alpha)}.
\end{equation}
Write $P_+$ and $\cP_+$ for the dominant integral weights and
coweights, $\htg\beta=\pair{\beta}{\rho^\vee}$, and
$\kappa=k+h^\vee$, where $h^\vee$ is the dual Coxeter number.

Let $\gamma_y$ denote the central character of the $\g$-Verma module
of highest weight $y$. Every central character has the form
$\gamma_{\xi-\rho}$, with $\xi$ unique up to $W$. In the conventions
of \cite[Section~1.8]{AL},
\begin{equation}\label{eq:label}
 T_{\lambda,\cmu}
 =L\bigl(\gamma_{\lambda-\kappa\nu(\bmu)}\bigr),
 \qquad (\lambda,\cmu)\in P_+\times\cP_+ .
\end{equation}
In particular $T_{0,0}=\W$. For all simple highest weight modules the
series \eqref{eq:Z} converges for $0<q<1$, since the corresponding
Verma module has series $\prod_{j\geq1}(1-q^j)^{-r}$
\cite[Proposition~5.6.6]{Ara}.

\subsection{The integral roots}
We use the untwisted affine Lie algebra $\widehat\g$ with central
element $K$ and derivation $D$, with $[D,x\otimes t^j]=jx\otimes t^j$.
Write $\Lambda_0$ and $\delta$ for the weights dual to $K$ and $D$.
Put
\[
 \Lambda=\xi-\rho+k\Lambda_0,\qquad
 \widehat\rho=\rho+h^\vee\Lambda_0 .
\]
The scalar product extends by $(\Lambda_0|\delta)=1$, with the two
new vectors isotropic and orthogonal to $\h^*$. An affine real root
$\alpha+n\delta$ is integral for $\Lambda$ precisely when
\begin{equation}\label{eq:int}
 \pair{\Lambda+\widehat\rho}{(\alpha+n\delta)^\vee}
 =\pair{\xi}{\alpha^\vee}+\frac{2\kappa n}{(\alpha|\alpha)}
 \ \in\Z .
\end{equation}
For a given $\alpha$ there is at most one such $n$, because
$\kappa\notin\Q$. Denote by $\Phi$ the set of roots for which it
exists, by $n_\alpha$ this integer, and by $m_\alpha$ the integer in
\eqref{eq:int}. This is the set $S(\xi)$ of \cite[Section~2.9]{AL},
with $n_\alpha=-q_\alpha$ in their notation. Our use of the
minus reduction removes the additional shift $-\htg\alpha$ in
\cite[Lemma~2.34]{AL}.

\begin{lemma}\label{lem:roots}
The set $\Phi$ is a reduced root system in its real span. There are a
weight $a$ and a coweight $b$ of $\Phi$ satisfying
\[
 \pair{a}{\alpha^\vee}=m_\alpha,\qquad \pair{\alpha}{b}=n_\alpha
 \qquad(\alpha\in\Phi).
\]
We may replace $\xi$ by a $W$-conjugate so that, for
$\Phi_+=\Phi\cap\Delta_+$,
\begin{equation}\label{eq:orientation}
 n_\alpha\geq0\quad(\alpha\in\Phi_+),\qquad
 m_\alpha\leq0\quad(\alpha\in\Phi_+,\ n_\alpha=0).
\end{equation}
For this choice $\xi-\rho$ is anti-dominant for $\g$ in the sense that
$\pair{\xi}{\alpha^\vee}\notin\Z_{>0}$ for all $\alpha\in\Delta_+$.
The map
\begin{equation}\label{eq:iota}
 \iota(\beta)=\beta+\pair{\beta}{b}\delta
\end{equation}
identifies $\Phi$ with the integral real root system of $\Lambda$,
including the positive systems.
\end{lemma}
\begin{proof}
The root system and the pairings follow from \cite[Lemma~2.33(a)--(c)]{AL}.
Indeed $\Phi$ is reflection stable and
\[
 (\xi|\alpha)=\tfrac12(\alpha|\alpha)m_\alpha-\kappa n_\alpha .
\]
The two coordinates in $\Q+\kappa\Q$ are rational linear forms
on the rational span of $\Phi$. They give $(a|\,\cdot\,)$ and
$-\pair{\,\cdot\,}{b}$, with $a$ in the span of $\Phi$ and
$b$ in the span of its coroots.

For sufficiently small $\varepsilon>0$, the sign of
$\pair{\alpha}{b-\varepsilon\nu^{-1}(a)}$ agrees with that of
$n_\alpha$ whenever $n_\alpha\ne0$. When $n_\alpha=0$ it is the
sign of $-m_\alpha$. Choose a Weyl element taking this real Cartan
element into the closed dominant chamber. Acting by the same element
on $\xi,a,b$ carries all the root data along by \eqref{eq:int}.
This proves \eqref{eq:orientation}. A finite root with integral
pairing against $\xi$ has $n_\alpha=0$, which proves anti-dominance.
An affine real root is positive if its $\delta$-coefficient is positive,
or if that coefficient is zero and its finite part is positive.
Consequently \eqref{eq:iota} preserves positivity. It is an isometry
onto its image, so it also intertwines the reflections.
\end{proof}

Fix this representative. Write $\widehat w$ for the integral
affine Weyl group element corresponding to $w\in W_\Phi$, the
Weyl group of $\Phi$. This identifies the Coxeter systems, since
the span of $\iota(\Phi)$ is nondegenerate and the reflections fix
its orthogonal complement pointwise. In particular
\begin{equation}\label{eq:equivariant}
 \Lambda-\widehat w\circ\Lambda=\iota(a-wa),
 \qquad \widehat w\circ\Lambda=\widehat w(\Lambda+\widehat\rho)-\widehat\rho,
\end{equation}
because $\Lambda+\widehat\rho-\iota(a)$ pairs to zero with the
integral coroots by \eqref{eq:int}.

\subsection{The finite root system}
Let $\salg$ be the complex semisimple Lie algebra with root system
$\Phi$ and positive system $\Phi_+$. We use the abstract root system,
so no embedding $\salg\subseteq\g$ is required. Put
$\rho_\Phi=\tfrac12\sum_{\alpha\in\Phi_+}\alpha$ and let
\[
 X=L_{\salg}(a-\rho_\Phi)
\]
be its simple highest weight module, which may be infinite dimensional.
For $\beta$ in the positive root lattice cone $Q_+(\Phi)=\Z_{\geq0}\Phi_+$
let $x^\beta$ be a formal monomial with
$x^{\beta+\gamma}=x^\beta x^\gamma$. Define
\begin{equation}\label{eq:K}
 K_a(x)=\prod_{\alpha\in\Phi_+}(1-x^\alpha)
  \sum_{\beta\in Q_+(\Phi)}
       \dim X_{a-\rho_\Phi-\beta}\,x^\beta .
\end{equation}
This is a polynomial by the finite Verma character expansion.
Write $K_a(q^b)$ for its evaluation at $x^\beta=q^{\pair{\beta}{b}}$.
For $\Phi=\varnothing$ we use the trivial module over the zero Lie
algebra and $K_a=1$.

\begin{proposition}\label{prop:numerator}
For $k\in\C\setminus\Q$ and $\xi$ chosen as in
Lemma~\ref{lem:roots}, one has
\begin{equation}\label{eq:char}
 Z_{L(\gamma_{\xi-\rho})}(q)
   =K_a(q^b)\prod_{j\geq1}(1-q^j)^{-r}.
\end{equation}
\end{proposition}
\begin{proof}
Write $M_{\salg}$ and $M_{\widehat\g}$ for Verma modules. For
the distinct $c\in W_\Phi a$ define $d_c$ by
\[
 \ch X=\sum_c d_c\,\ch M_{\salg}(c-\rho_\Phi).
\]
Clearing the denominator in \eqref{eq:K} gives
\begin{equation}\label{eq:finiteK}
 K_a(x)=\sum_{c:\,d_c\ne0}d_c\,x^{a-c}.
\end{equation}
In particular $a-c\in Q_+(\Phi)$ for these $c$. We claim that
\begin{equation}\label{eq:affine}
 \ch L_{\widehat\g}(\Lambda)
 =\sum_c d_c\,\ch M_{\widehat\g}\bigl(\Lambda-\iota(a-c)\bigr).
\end{equation}

Let $a_-$ be the anti-dominant member of $W_\Phi a$ and set
$\Lambda_-=\Lambda-\iota(a-a_-)$. This shift is in the affine
root lattice and preserves the integral roots. At $a_--\rho_\Phi$
and $\Lambda_-$ the shifted pairings with corresponding positive
integral coroots are both $\pair{a_-}{\alpha^\vee}\leq0$.
Thus the two integral Coxeter systems and the subgroups generated
by reflections of zero shifted pairing agree. Also $\kappa\ne0$.

Take the shortest $w$ with $wa_-=a$. Apply
\cite[Theorem~1.1(ii)]{KT} to $\salg$ and $\widehat\g$.
Both expansions assign to $y\leq w$ the coefficient
$(-1)^{\ell(w)-\ell(y)}P_{y,w}(1)$, using the length, Bruhat
order and Kazhdan--Lusztig polynomials of $W_\Phi$. The two Verma
weights are $ya_--\rho_\Phi$ and $\Lambda-\iota(a-ya_-)$ by
\eqref{eq:equivariant}. Summing over $y$ with $ya_-=c$ proves
\eqref{eq:affine} even for singular $a$. For $\Phi=\varnothing$
the affine formula has only the identity term.

For an affine weight $\Gamma$ let $\bar\Gamma$ denote its finite
part. Since $\bar\Lambda=\xi-\rho$ is anti-dominant for $\g$,
Arakawa's formula \cite[Theorem~7.7.1, second equality]{Ara}
applies to $L(\gamma_{\bar\Lambda})$. A Verma term with highest
weight $\Gamma=\Lambda-\iota(a-c)$ in \eqref{eq:affine} contributes
the series $\prod_{j\geq1}(1-q^j)^{-r}$ multiplied by its
coefficient and shifted, relative to the lowest conformal weight,
by
\[
 \frac{|\bar\Gamma+\rho|^2-|\bar\Lambda+\rho|^2}{2\kappa}
 =\pair{\Lambda-\Gamma}{D}
 =\pair{a-c}{b}.
\]
Here $|u|^2=(u|u)$ is bilinear. The first equality follows by
expanding $|\Gamma+\widehat\rho|^2=|\Lambda+\widehat\rho|^2$ at
shifted level $\kappa$. The second follows from \eqref{eq:iota}.
Thus \eqref{eq:finiteK} gives \eqref{eq:char}.
\end{proof}

\section{Specialization and classification}\label{sec:classification}

The right side of \eqref{eq:finiteK} can be evaluated at $q^b$
even if some $n_\alpha$ vanish. Direct substitution in the sum in
\eqref{eq:K} could give an infinite coefficient. The next bound
uses the highest weight vector of $X$ to control precisely those
directions.

\begin{lemma}\label{lem:levi}
For the data of Lemma~\ref{lem:roots} and $0<q<1$,
\begin{equation}\label{eq:lower}
 K_a(q^b)\ \geq\
 \prod_{\substack{\alpha\in\Phi_+\\ n_\alpha>0}}
                  (1-q^{n_\alpha}).
\end{equation}
\end{lemma}
\begin{proof}
Since $b$ is dominant, $\Phi_0=\{\alpha\in\Phi\mid n_\alpha=0\}$
is generated by the simple roots of degree zero. Let $\mathfrak l$
be the derived algebra of the corresponding Levi subalgebra and put
$\Phi_{0,+}=\Phi_0\cap\Phi_+$. The highest weight vector $v$ of
$X$ generates a quotient of an $\mathfrak l$-Verma module. The
shifted pairings for $\alpha\in\Phi_{0,+}$ are $m_\alpha\leq0$
by \eqref{eq:orientation}, since $\rho_\Phi$ and the Levi
half-sum agree on the simple coroots of $\Phi_0$. This Verma
module is simple \cite[Introduction, (1)]{Ara}, so it embeds in
$X$. The lowering operators retain their full root degrees. Thus,
coefficientwise,
\[
 \sum_{\beta\in Q_+(\Phi)}
       \dim X_{a-\rho_\Phi-\beta}\,x^\beta
 \ \succeq\
 \prod_{\alpha\in\Phi_{0,+}}(1-x^\alpha)^{-1}.
\]

For $0<s,q<1$ substitute
$x^\beta=s^{\htg\beta}q^{\pair{\beta}{b}}$.
Each positive root of $\Phi$ has positive height in $\Delta$.
Both sides converge, since the character of $X$ is bounded above
by that of its Verma module, whose normalized character is the
product of the geometric series for the positive roots.
Multiply the resulting numerical inequality by the positive number
$\prod_{\alpha\in\Phi_+}(1-s^{\htg\alpha}q^{n_\alpha})$.
By \eqref{eq:K} this gives
\[
 K_a(s^{\rho^\vee}q^b)
 \ \geq\ \prod_{\alpha\in\Phi_+\setminus\Phi_{0,+}}
       (1-s^{\htg\alpha}q^{n_\alpha}).
\]
Both sides are now finite polynomials in $s$. Setting $s=1$ by
continuity proves \eqref{eq:lower}.
\end{proof}

For the vacuum \eqref{eq:label} gives
$\xi=\rho-\kappa\nu(\rho^\vee)$, hence $\Phi=\Delta$,
$a=\rho$, $b=\rho^\vee$ and $X$ trivial. Proposition~\ref{prop:numerator}
therefore gives
\begin{equation}\label{eq:vac}
 Z_{\W}(q)
 =\prod_{\alpha\in\Delta_+}(1-q^{\htg\alpha})
     \prod_{j\geq1}(1-q^j)^{-r}.
\end{equation}

\noindent\emph{A singular example.}
In type $A_2$ let $a=\varpi_2$, $b=\check\varpi_2$ and
$\xi=a-\kappa\nu(b)$. The degrees of
$\alpha_1,\alpha_2,\alpha_1+\alpha_2$ are $0,1,1$, with
$m_{\alpha_1}=0$. In Proposition~\ref{prop:numerator} we have
$a_-=-\varpi_1$ and $w=s_2s_1$. All $P_{y,w}$ for $y\le w$
equal $1$. The terms for $1,s_2$ cancel since $s_2a_-=a_-$,
and $a-s_1a_-=\alpha_2$. Thus $K_a(x)=1-x^{\alpha_2}$, and
\eqref{eq:char}, \eqref{eq:vac} and the bound \eqref{eq:lower} give
\[
 \frac{Z_{L(\gamma_{\xi-\rho})}(q)}{Z_\W(q)}
 =\frac{1}{(1-q)(1-q^2)}\ \ge\ \frac{1}{1-q^2}.
\]
Every Weyl conjugate has a pair of opposite roots of degree zero.
Thus none satisfies condition $(\star)$ of \cite[Section~2.9]{AL},
which requires $n_\alpha\ge\htg\alpha$ for $\alpha\in\Phi_+$.

\begin{proof}[Proof of Theorem~\ref{thm:main}]
The principal algebra $\W$ is of CFT type by its PBW basis
\cite[Proposition~4.12.1]{Ara}, so \eqref{eq:bound} gives
(i) $\Rightarrow$ (ii).
For (ii) $\Rightarrow$ (iii) write $\gamma=\gamma_{\xi-\rho}$
with the representative of Lemma~\ref{lem:roots}. By
\eqref{eq:char}, \eqref{eq:lower} and \eqref{eq:vac},
\begin{equation}\label{eq:ratio}
 \frac{Z_{L(\gamma)}(q)}{Z_{\W}(q)}
 =\frac{K_a(q^b)}{\prod_{\alpha\in\Delta_+}(1-q^{\htg\alpha})}
 \ \geq\
 \frac{\prod_{\alpha\in\Phi_+,\,n_\alpha>0}(1-q^{n_\alpha})}
      {\prod_{\alpha\in\Delta_+}(1-q^{\htg\alpha})}.
\end{equation}
Each factor $1-q^j$ for $j\geq1$ has a simple zero at $q=1$.
Since $\Phi_+\subseteq\Delta_+$, the right side tends to $+\infty$
unless
\begin{equation}\label{eq:full}
 \Phi=\Delta,\qquad n_\alpha>0\quad(\alpha\in\Delta_+).
\end{equation}
In particular a proper subsystem of full rank is excluded as well.

Under \eqref{eq:full}, $b=\cmu+\rho^\vee$ with $\cmu\in\cP_+$,
and $X=L_{\g}(a-\rho)$. Since all root degrees are positive,
\eqref{eq:K} now gives
\begin{align}
 \frac{Z_{L(\gamma)}(q)}{Z_{\W}(q)}
 &=
 \prod_{\alpha\in\Delta_+}
  \frac{1-q^{\pair{\alpha}{b}}}{1-q^{\htg\alpha}}
 \sum_{\beta\in Q_+(\Delta)}
   \dim X_{a-\rho-\beta}\, q^{\pair{\beta}{b}} .
 \label{eq:fullratio}
\end{align}
The product tends to the positive number
\begin{equation}\label{eq:dual}
 \prod_{\alpha\in\Delta_+}
 \frac{\pair{\alpha}{\cmu+\rho^\vee}}{\pair{\alpha}{\rho^\vee}}
 =\dim\cE_{\cmu}
\end{equation}
by the Weyl dimension formula for the dual root system. By monotone
convergence the sum in \eqref{eq:fullratio} tends to $\dim X$,
possibly infinite. Thus boundedness implies that $X$ is finite
dimensional. Equivalently $\lambda=a-\rho\in P_+$. Equations
\eqref{eq:length} and \eqref{eq:int} give
$\xi=a-\kappa\nu(b)$ on all coroots, hence in $\h^*$. This is
exactly \eqref{eq:label}. The same argument proves divergence for
every module outside the list.

Conversely, for $\lambda\in P_+$ and $\cmu\in\cP_+$ the representative
$\xi=\lambda+\rho-\kappa\nu(\cmu+\rho^\vee)$ satisfies
\eqref{eq:full} and \eqref{eq:orientation}. Equations
\eqref{eq:fullratio} and \eqref{eq:dual} give the limit in
\eqref{eq:dimension}. If two such representatives are $W$-conjugate,
the same Weyl element carries their two rational parts and their two
coefficients of $\kappa$ to each other, since $\kappa\notin\Q$.
Both coweights shifted by $\rho^\vee$ lie in the open dominant
chamber, so this element is the identity. The labels are unique.

Finally, \cite[Theorem~2.30]{AL} gives a nonzero intertwining
operator from $T_{\lambda,0},T_{0,\cmu}$ to $T_{\lambda,\cmu}$.
Its coefficients span a nonzero submodule by the commutator
formula, hence the simple target. The inputs are nonnegatively
graded relative to their lowest weights. Their $C_1$-quotients
have dimensions $\dim E_\lambda$ and $\dim\cE_{\cmu}$ by
\cite[Theorem~2.1]{AL} and Feigin--Frenkel duality
\cite[Theorem~2.2]{AF}. The dual level is irrational since the
shifted levels multiply to the reciprocal of the lacing number.
Huang's form of Nahm's inequality \cite[Theorem~3.5]{Hua} bounds
the target quotient dimension by the product of these dimensions.
This gives (i), and \eqref{eq:bound} gives equality.
\end{proof}

\subsection{The graded quotient}\label{sec:free}

The equality in \eqref{eq:dimension} determines the graded quotient.
Use \eqref{eq:Z} on $T_{\lambda,\cmu}$ and the induced grading on
the quotient.

\begin{theorem}\label{thm:free}
Let $\g$ be a finite-dimensional complex simple Lie algebra,
$k\in\C\setminus\Q$, and $T=T_{\lambda,\cmu}$ for
$(\lambda,\cmu)\in P_+\times\cP_+$. For any graded complement $E$
of $C_1(T)$ in $T$ the maps
\begin{align}
 (\gr^F\W)\otimes E&\longrightarrow\gr^F T,
       & f\otimes e&\longmapsto f\,\sigma_0(e),\label{eq:gradediso}\\
 \W\otimes E&\longrightarrow T,
       & u\otimes e&\longmapsto u_{-1}e\label{eq:liniso}
\end{align}
are isomorphisms of bigraded $\gr^F\W$-modules and of graded vector
spaces, respectively. Here $E$ has Li degree zero in
\eqref{eq:gradediso}. Moreover
\begin{align}
 Z_{T/C_1(T)}(q)
 &=\frac{Z_T(q)}{Z_{\W}(q)}\notag\\
 &=\prod_{\alpha\in\Delta_+}
     \frac{1-q^{\pair{\alpha}{\bmu}}}{1-q^{\htg\alpha}}
   \sum_{\eta\in\wt E_\lambda}
      \dim E_\lambda(\eta)\,q^{\pair{\lambda-\eta}{\bmu}},
 \label{eq:polynomial}
\end{align}
where $E_\lambda(\eta)$ denotes the $\eta$-weight space.
\end{theorem}
\begin{proof}
The algebra $\gr^F\W$ is a polynomial algebra. To see this for the
specific filtration used here, choose the PBW generators
$W_1,\ldots,W_r$ of \cite[Proposition~4.12.1]{Ara}, with conformal
weights $d_i+1$, where $d_i$ are the exponents. The symbols of
their derivatives generate $\gr^F\W$ by
\cite[Section~2.5, (16), Corollary~2.6.2]{AraC}.
Thus a polynomial algebra with one variable of weight $d_i+1+j$
for each $1\leq i\leq r$, $j\geq0$, surjects onto $\gr^F\W$.
Its graded dimension is the PBW graded dimension of $\W$, which
is preserved by the Li filtration. All homogeneous components are
finite dimensional, so the surjection is injective.

Theorem~\ref{thm:main} now gives the equality required by
Lemma~\ref{lem:bound}. This proves \eqref{eq:gradediso}.
Give $\W\otimes E$ the filtration $F^p\W\otimes E$.
The map \eqref{eq:liniso} preserves this filtration and its
associated graded map is \eqref{eq:gradediso}, by
\cite[Lemma~4.2, (4.6)]{Li}. Both filtrations are finite in each
conformal grade, so \eqref{eq:liniso} is an isomorphism in each
grade. Taking graded dimensions and then applying
\eqref{eq:fullratio} proves \eqref{eq:polynomial}.
\end{proof}

Dividing the character in \cite[(4.19)]{AF} by its specialization
at $\lambda=\cmu=0$ therefore gives the Hilbert series of
$T/C_1(T)$. Taking Li degree zero gives
\[
 T/C_2(T)\cong R_{\W}\otimes E
\]
as graded $R_{\W}$-modules.

\subsection{Arbitrary lower-bounded modules}

Write $M_{[h]}$ for the generalized $L(0)$-eigenspace of
weight $h$. For $0<q<1$ set
\begin{equation}\label{eq:realseries}
       \mathcal Z_M(q)=\sum_{h\in\C}q^{\operatorname{Re}h}
                                    \dim M_{[h]},
\end{equation}
taking the supremum of finite subsums and interpreting every
infinite dimension as $+\infty$. For $M$ as in \eqref{eq:Z} this
gives $\mathcal Z_M(q)=q^{\operatorname{Re}h}Z_M(q)$.

\begin{theorem}\label{thm:ratioall}
Let $\g$ be a finite-dimensional complex simple Lie algebra and
$k\in\C\setminus\Q$. For every lower-bounded generalized
$\W^k(\g)$-module $M$ one has
\[
    \lim_{q\uparrow1}\frac{\mathcal Z_M(q)}{Z_{\W^k(\g)}(q)}
          =\dim M/C_1(M) .
\]
If the lower limit is finite, $M$ is a finite direct sum of
the $T_{\lambda,\cmu}$.
\end{theorem}
\begin{proof}
Every simple lower-bounded generalized module $S$ is
some $L(\gamma)$. Indeed it is generated by a single generalized
weight vector, so its weights lie in one coset of $\Z$ and
there is a lowest space $S_{[h]}$. This space is simple over
the Zhu algebra. To see this, any nonzero vector in it generates
$S$. In a word of modes of total degree zero, commute positive
degrees to the left and negative degrees to the right. Each
commutator is a finite sum of single modes, so induction on
length and inversions applies. Only words of degree-zero modes
can survive on $S_{[h]}$. These act there through the Zhu algebra.
This algebra is the center of $U(\g)$, a finitely generated
commutative $\C$-algebra. Thus $S_{[h]}$ has dimension one and
\cite[Theorem~1.13(a),(b)]{AL} realizes $S$ as the simple
quotient of the corresponding Verma module.

Write $f_M(q)=\mathcal Z_M(q)/Z_{\W}(q)$. For a simple $S$ of
lowest weight $h$, we have $f_S=q^{\operatorname{Re}h}Z_S/Z_{\W}$,
so Theorem~\ref{thm:main} gives the formula, with limit at least one.
For $C_1$-cofinite $M$ use the direct sum decomposition of
Corollary~\ref{cor:cat}.

Conversely, suppose $D=\liminf_{q\uparrow1} f_M(q)<\infty$.
For any chain $M_0\subsetneq\cdots\subsetneq M_l$ in $M$ choose
a simple subquotient $S_i$ of each $M_i/M_{i-1}$, by taking a
simple quotient of a nonzero cyclic submodule. Generalized weight
spaces are exact, since one can project any lift to the prescribed
weight. Thus
\[
 D\ \ge\ \sum_{i=1}^l\lim_{q\uparrow1}f_{S_i}(q)\ \ge\ l .
\]
A longest chain from $0$ to $M$ is therefore a composition series
and every factor is $C_1$-cofinite. Extensions preserve
$C_1$-cofiniteness by \cite[Lemma~1.7(c)]{AL}. Thus the finite
case applies whenever the lower limit is finite, and otherwise
both sides are infinite.
\end{proof}

\appendix
\section{Character growth}\label{app:growth}

One can replace the series in Theorem~\ref{thm:ratioall} by
dimensions in a single interval. For real $x$ set
\begin{equation}\label{eq:window}
 b_M(x)=\sum_{x-1<\operatorname{Re}h\le x}\dim M_{[h]} .
\end{equation}
For the vacuum module this is $\dim\W_{\lfloor x\rfloor}$,
positive for $x\ge2$.

\begin{theorem}\label{thm:all}
For any finite-dimensional complex simple Lie algebra $\g$,
$k\in\C\setminus\Q$ and lower-bounded generalized
$\W^k(\g)$-module $M$,
\begin{equation}\label{eq:all}
    \lim_{x\to+\infty}\frac{b_M(x)}{b_{\W^k(\g)}(x)}
 =\dim M/C_1(M) .
\end{equation}
A finite lower limit forces $M$ to be a finite
direct sum as in Corollary~\ref{cor:cat}.
\end{theorem}

\subsection{Dimensions in a single grade}\label{sec:local}

For a simple $L=L(\gamma)$ the ratio $Z_L/Z_\W$ is rational by
\eqref{eq:ratio} and has a positive or infinite limit at one by
Theorem~\ref{thm:main}. Denote its pole order by $e$ (zero for
a finite limit) and its leading coefficient in $1-q$ by $c_L$.
Thus $m=|\Delta_+|-e$ is the order of vanishing of $K_a(q^b)$.
By \eqref{eq:finiteK},
\begin{equation}\label{eq:constant}
 c_L=\frac{(-1)^m}{\prod_{\alpha\in\Delta_+}\htg\alpha}
      \sum_{c\in W_\Phi a}d_c\binom{\pair{a-c}{b}}{m}>0 .
\end{equation}

\begin{proposition}\label{prop:local}
For a finite-dimensional complex simple Lie algebra $\g$ of
rank $r$, $k\in\C\setminus\Q$, and $L=L(\gamma)$ of lowest
weight $h$, we have for every fixed $j\in\Z$
\begin{equation}\label{eq:local}
 \frac{\dim L_{h+n+j}}{\dim\W^k(\g)_n}
          \ \sim\ c_L\left(\frac{6n}{\pi^2 r}\right)^{e/2}
                        \qquad(n\to\infty).
\end{equation}
\end{proposition}
\begin{proof}
The numerator in \eqref{eq:char} can have cancellations to
high order. We keep it inside the coefficient integral. Write
\[
 P(q)=\prod_{l\ge1}(1-q^l)^{-r},\qquad
 H(z)=\log P(e^{-z})
    =r\sum_{l,u\ge1}\frac{e^{-luz}}u
                        \quad(\operatorname{Re}z>0).
\]
Set $A=\pi^2r/6$. For $t\downarrow0$,
\begin{align*}
       -H'(t)&=A t^{-2}+O(t^{-1}),\\
        H''(t)&=2A t^{-3}+O(t^{-2}),\qquad
  \sup_{y\in\mathbb R}|H^{(3)}(t+iy)|=O(t^{-4}).
\end{align*}
For the first two estimates use the Riemann sums of
$x/(e^x-1)$ and $x^2e^x/(e^x-1)^2$ on the positive half-line.
Their integrals are $\pi^2/6$ and $\pi^2/3$ by geometric
expansion, and the errors with mesh $t$ are $O(t)$ since the
derivatives are integrable. For the third estimate sum
$\sum_{l\ge1}l^3 e^{-ltu}=O((tu)^{-4})$ against $ru^2$.
The bound in this sum is uniform in $tu>0$, by differentiating
the geometric series.

Take $t=\sqrt{A/n}$. For fixed real $v$ and $y=t^{3/2}v$,
Taylor expansion gives
\[
           H(t+iy)-H(t)+i(n+j)y\longrightarrow -Av^2 .
\]
To bound the rest of the integral, retain the $u=1$ part
of the real difference. With $s=e^{-t}$ and $|y|\le\pi$,
\begin{align*}
 H(t)-\operatorname{Re}H(t+iy)
 &\ge r\sum_{l\ge1}s^l(1-\cos(ly))\\
 &=\frac{rs(1+s)(1-\cos y)}
       {(1-s)((1-s)^2+2s(1-\cos y))}
 \ \ge\ C\frac{y^2}{t(t^2+y^2)}
\end{align*}
for some $C>0$ and all sufficiently small $t$.

Let $B(q)=(1-q)^u B_0(q)$ be a polynomial with $B_0(1)\ne0$
and $u\ge0$ an integer. Cauchy's formula gives
\begin{align*}
 \frac{[q^{n+j}]B(q)P(q)}{e^{(n+j)t}P(e^{-t})}
 =\frac1{2\pi}\int_{-\pi}^{\pi}
       B(e^{-t-iy})e^{H(t+iy)-H(t)+i(n+j)y}\,dy .
\end{align*}
The part with $|y|>t$ is $O(e^{-C/(2t)})$. For $|y|\le t$
substitute $y=t^{3/2}v$. The factor $t^{-u}B(e^{-t-iy})$
is uniformly bounded there and tends to $B_0(1)$ for each
fixed $v$. The exponential is bounded by $e^{-Cv^2/2}$.
Dominated convergence now gives
\begin{equation}\label{eq:localpoly}
 [q^{n+j}]B(q)P(q)
   \sim\frac{B_0(1)}{2\sqrt{\pi A}}\,
              t^{u+3/2}e^{nt}P(e^{-t}).
\end{equation}
Here $e^{jt}\to1$. Apply the formula to $K_a(q^b)$ of order
$m$ and to the vacuum numerator in \eqref{eq:vac} of order
$|\Delta_+|$, with $j=0$ in the latter. Their ratio gives
\eqref{eq:local}.
\end{proof}

\begin{proof}[Proof of Theorem~\ref{thm:all}]
For a simple $L$ with lowest weight $h$ we have
$b_L(x)=\dim L_{h+\lfloor x-\operatorname{Re}h\rfloor}$.
With $n=\lfloor x\rfloor$ there are at most two shifts $j$ in
\eqref{eq:local}. Thus the ratio tends to $c_L$ when $e=0$
and to $+\infty$ otherwise, as required by Theorem~\ref{thm:main}.

Since $b_M(x)$ is additive in short exact sequences, the chain
argument of Theorem~\ref{thm:ratioall} applies. Each simple
subquotient contributes at least one to the lower limit. A
finite lower limit therefore bounds the length and forces
all factors to be $C_1$-cofinite. Corollary~\ref{cor:cat}
then reduces the formula to the simple case.
\end{proof}

For a nonzero finite-length module the leading term for
$b_M(x)/b_\W(x)$ is given by \eqref{eq:local} with $n=\lfloor x\rfloor$,
the largest $e$ among its factors, and $c_L$ replaced by the sum
of the constants at that order, counting multiplicities.

\subsection{Two rank-two examples}
The two ways in which \eqref{eq:full} can fail already occur in
rank two. We use fundamental weights $\varpi_i$ and fundamental
coweights $\check\varpi_i$.

\begin{example}\label{ex:A2}
In type $A_2$ keep $b=\check\varpi_2$ and replace $a$ in
Section~\ref{sec:classification} by $-\varpi_1+\varpi_2$.
Again $\xi=a-\kappa\nu(b)$ gives degrees $0,1,1$, but now
$m_{\alpha_1}=-1$ and the singular root is $\alpha_1+\alpha_2$.
Here $a_-=s_2a=-\varpi_2$, so the interval $[1,s_2]$ gives
$K_a(x)=1-x^{\alpha_2}$ directly. The ratio is again
$1/((1-q)(1-q^2))$.
\end{example}

\begin{example}\label{ex:B2}
In type $B_2$ use orthonormal coordinates $e_1,e_2$ with simple
roots $e_1-e_2,e_2$. Take
\[
 \xi=e_1-\kappa(\tfrac32e_1+\tfrac12e_2).
\]
By \eqref{eq:int} the two positive long roots $e_1-e_2,e_1+e_2$
are integral with degrees $1,2$ and pairings $m_\alpha=1,1$.
The short roots would require half-integral degrees and do not occur.
Thus $\Phi$ has type $A_1\times A_1$, of rank two, and $X$ is trivial.
The heights in $\Delta_+$ are $1,1,2,3$. Consequently
\[
 \frac{Z_{L(\gamma_{\xi-\rho})}(q)}{Z_\W(q)}
 =\frac{(1-q)(1-q^2)}{(1-q)^2(1-q^2)(1-q^3)}
 =\frac1{(1-q)(1-q^3)} .
\]
\end{example}

In Examples~\ref{ex:A2} and~\ref{ex:B2} we have $e=2$ and
$c_L=1/2,1/3$, respectively. The leading terms in
\eqref{eq:local} are $3n/(2\pi^2)$ and $n/\pi^2$.

\subsection{The order of the pole}\label{sec:pole}

We now compute the exponent in \eqref{eq:local} from the root
system and the highest weight module in \eqref{eq:K}. The key
case is specialization at a wall of the dominant chamber.

\begin{theorem}\label{thm:pole}
Let $\g$ be a finite-dimensional complex simple Lie algebra,
$k\in\C\setminus\Q$, and $L=L(\gamma_{\xi-\rho})$. Use the
representative in Lemma~\ref{lem:roots} and set
$X=L_{\salg}(a-\rho_\Phi)$ as in \eqref{eq:K}. Then
\begin{equation}\label{eq:pole}
 \lim_{q\uparrow1}(1-q)^e\frac{Z_L(q)}{Z_\W(q)}\in(0,\infty),
 \qquad
 e=|\Delta_+|-|\Phi_+|+\operatorname{GKdim} X .
\end{equation}
For the empty root system the last summand is zero.
\end{theorem}
\begin{proof}
Put $N=|\Phi_+|$ and $d=\operatorname{GKdim}X$. We show that
$K_a(q^b)$ has a zero of order exactly $N-d$, where order zero
means a nonzero value. If $\Phi$ is empty this is immediate.

We use height in the ambient root system throughout. Let
$H_X(s)$ be the series of the weight spaces in \eqref{eq:K}
graded by $\htg\beta$. Its pole order at one is $d$.
Indeed this series is rational by \eqref{eq:K}. Its cumulative
dimensions have the same growth exponent as the PBW filtration
on $X$ generated by a highest weight vector. A lowering root
vector raises height by at least one and by at most the maximal
height of a positive root. To see the assertion about pole
order explicitly, suppose $H_X(e^{-t})$ has order $t^{-j}$ at
zero. The cumulative dimension through height $m$ is bounded by
$\exp(1)H_X(e^{-1/m})=O(m^j)$ for $m\geq1$. If $j>0$ and the growth
exponent were smaller than $j$, the cumulative dimension would
be $O((m+1)^{j-\epsilon})$ for some $\epsilon>0$.
Multiplying its series by $1-s$ would give
$H_X(e^{-t})=O(t^{-j+\epsilon})$, a contradiction.
This also covers finite-dimensional $X$, with $j=0$.

For any $u$ in the real span of the coroots with
$\pair{\alpha}{u}>0$ for all $\alpha\in\Phi_+$, the degrees $\pair{\beta}{u}$ and $\htg\beta$ are comparable on
$Q_+(\Phi)$. Thus \eqref{eq:K} gives
$K_a(e^{-tu})=O(t^{N-d})$ as $t\downarrow0$.
Each Taylor coefficient in $t$ of this finite exponential sum
is a polynomial in $u$. The coefficients of orders below $N-d$
vanish on an open cone and therefore vanish also at $u=b$.

It remains to rule out higher order at $b$. Write
$\Phi_{0,+}$ and $\mathfrak l$ as in Lemma~\ref{lem:levi},
put $N_0=|\Phi_{0,+}|$, and let
\[
 D_0(s)=\prod_{\alpha\in\Phi_{0,+}}(1-s^{\htg\alpha}).
\]
Let $X(n)$ be the sum of weight spaces of $X$ with
$\pair{\beta}{b}=n$, and write $H_n(s)$ for its height series.
We claim that for some $c>0$ independent of $n$,
\begin{equation}\label{eq:slice}
 r_n:=\lim_{s\uparrow1}D_0(s)H_n(s)\in\Z_{\geq0},\qquad
 D_0(s)H_n(s)\leq r_n s^{cn}\quad(0<s<1).
\end{equation}

To prove the claim let $A=U(\mathfrak n^-_{\mathfrak l})$,
graded by height, so $H_A=1/D_0$. Denote the Verma module
of highest weight $a-\rho_\Phi$ by $M$ and its degree-$n$ part for $b$ by $M(n)$.
By PBW, as an $\mathfrak l$-module,
\[
 M(n)=F_n\otimes M_{\mathfrak l},
 \qquad F_n=U(\mathfrak u^-)_n ,
\]
where $\mathfrak u^-$ is the opposite nilradical of the
parabolic with Levi roots $\Phi_0$, and $M_{\mathfrak l}$
is the Verma module of the highest vector for $\mathfrak l$.
The action on $F_n$ is the adjoint action. All root vectors in
$\mathfrak u^-$ have strictly positive lowering degree for $b$,
so $\dim F_n<\infty$ and their PBW monomials in $F_n$ have
height at least $cn$. One may take the minimum of
$\htg\alpha/n_\alpha$ over $n_\alpha>0$, or $1$ if the list
is empty.

Take restricted weight-space duals with the Chevalley
anti-involution fixing the Cartan. The simple module $X$ is
self-dual, as is $M_{\mathfrak l}$ by
Lemma~\ref{lem:levi}. Dualizing $M\to X$ therefore embeds
$X(n)$ in $F_n^\vee\otimes M_{\mathfrak l}$, preserving height.
The latter is graded free over $A$ with generators
$f\otimes v$ for a weight basis of $F_n^\vee$ and the highest
vector $v$ of $M_{\mathfrak l}$. Indeed the diagonal action of
a PBW monomial $a$ gives $f\otimes av$ plus terms of smaller
PBW degree in the second factor. This triangular change of basis
preserves total weight. Each free generator has height at least $cn$.

Filter the embedded $X(n)$ by intersecting with the successive
partial sums of these free summands. Each nonzero subquotient
is a graded left ideal of $A$ shifted by some $j\geq cn$.
It lies in the corresponding free summand and contains a
shifted copy of $A$, by multiplying a nonzero homogeneous element
on the left. Here $A$ is a domain by PBW. Hence its height series
multiplied by $D_0(s)$ lies between $s^{j+m}$ and $s^j$ for
some $m\geq0$. Each nonzero subquotient contributes one to
$r_n$ in the limit, proving \eqref{eq:slice}.

We have $r_n\leq\dim F_n$, whose series is a finite product of
geometric series. Thus for $0<q<1$ we can multiply the
two-variable character by $D_0(s)$ and let $s\uparrow1$
term by term using \eqref{eq:slice}. By \eqref{eq:K} this gives
\begin{equation}\label{eq:rankseries}
 R(q):=\sum_{n\geq0}r_n q^n
   =\frac{K_a(q^b)}
    {\prod_{\alpha\in\Phi_+\setminus\Phi_{0,+}}(1-q^{n_\alpha})}.
\end{equation}
On the other hand, summing \eqref{eq:slice} gives
$R(s^c)\geq D_0(s)H_X(s)$. With $s=e^{-t}$ the right side is
asymptotic to a positive constant times $t^{N_0-d}$.
Equation \eqref{eq:rankseries} therefore bounds
$K_a(e^{-ctb})$ below by a positive constant times $t^{N-d}$
for small $t>0$. This proves the required order. Dividing by
the vacuum numerator in \eqref{eq:ratio} gives \eqref{eq:pole}.
\end{proof}

\subsection{The smallest positive order}

The two terms in the formula for $e$ have different origins.
We compare the number of missing positive roots for a proper
integral subsystem with the Gelfand--Kirillov dimensions of
infinite-dimensional highest weight modules for the full system.

\begin{theorem}\label{thm:gap}
For a finite-dimensional complex simple Lie algebra $\g$ of rank
$r$ and $k\in\C\setminus\Q$, the minimum of the pole order in
Theorem~\ref{thm:pole} over all simple highest weight modules
outside the list in Theorem~\ref{thm:main} is
\[
\begin{array}{c|rrrrrrrrr}
 \g&A_r&B_r&C_r&D_r&E_6&E_7&E_8&F_4&G_2\\ \hline
 \min e&r&r&r&2r-3&11&17&29&8&3 .
\end{array}
\]
\end{theorem}

\begin{proof}
Write $\theta$ for the highest root and $G$ for the adjoint
group. We record a root count used in both bounds. For a long
root $\gamma$ set
\[
       D_\gamma=\{\beta\in\Delta:\gamma+\beta\in\Delta\}.
\]
The root string property gives $D_\gamma=\{\beta:
(\beta|\gamma)=-1\}$. The Killing form identity
$\sum_{\beta\in\Delta}(\beta|\gamma)^2=2h^\vee(\gamma|\gamma)$
and the contribution $8$ of $\pm\gamma$ give
$|D_\gamma|=2h^\vee-4$. Hence for a root vector $e_\theta$,
\begin{equation}\label{eq:mindim}
 \dim G e_\theta=\dim[\g,e_\theta]=2+|D_\theta|=2h^\vee-2 .
\end{equation}
The two additional directions come from the Cartan subalgebra
and the root space of $-\theta$.

\smallskip
\noindent\emph{Lower bounds.}
Suppose first that $\Phi\ne\Delta$. The span of the missing
roots is invariant under $W$. Reflections in $\Phi$ permute
the missing roots, and each missing root belongs to the span.
By irreducibility the span has dimension $r$, proving
$|\Delta_+|-|\Phi_+|\ge r$.

In a simply laced system we can conjugate a missing root to
$\theta$. There are $h^\vee-2$ decompositions of $\theta$ into
an unordered pair of positive roots. Indeed $-\beta$ and
$\theta+\beta$ for $\beta\in D_\theta$ give every such pair
twice. The pairs are disjoint. For a pair $\delta,\epsilon$
we have $s_\delta\epsilon=\theta$, so at least one member
is missing from $\Phi$. Counting also $\theta$ gives a deficit
of at least $h^\vee-1$. In $F_4$ and $G_2$ a proper subsystem
has at most $16$ and $3$ positive roots respectively, by the
classification of finite root systems. In rank at most four
the largest possibility other than $F_4$ is $B_4$ or $C_4$,
and a subsystem of $G_2$ cannot have type $B_2$ by the root
lengths. The corresponding deficits are at least $8$ and $3$.

Suppose now that $\Phi=\Delta$ and $X$ is infinite dimensional.
Let $J$ denote its annihilator in $U(\g)$. The associated
variety $\mathcal V(J)$, identified with a subset of $\g$ by
the invariant form, is a nonzero closed $G$-stable cone. Indeed
if it were supported at zero, the PBW graded quotient by
$\gr J$ would be finite dimensional, as would the cyclic
module $X$. The cone contains $e_\theta$. Its linear span is
the adjoint representation, so some element has nonzero
$e_\theta$ component. Apply the cocharacter $\rho^\vee(t)$
and multiply by $t^{-\htg\theta}$. The limit as $t\to+\infty$
is a nonzero multiple of $e_\theta$. Now \cite[(3.2.1)]{Pr}
and \eqref{eq:mindim} give
\begin{equation}\label{eq:lowergk}
    2\operatorname{GKdim}X\ge\dim\mathcal V(J)\ge2h^\vee-2 .
\end{equation}
Together with Theorem~\ref{thm:pole} these are the asserted
lower bounds.

\smallskip
\noindent\emph{Examples with a proper subsystem.}
Take $\xi=a_0-\kappa\nu(b_0)$ with rational $a_0,b_0$.
By \eqref{eq:int}, $\alpha\in\Phi$ if and only if
$\pair{a_0}{\alpha^\vee}$ and $\pair{\alpha}{b_0}$ are both
integral. In the following examples both pairings are positive
on $\Phi_+$, so $X$ is finite dimensional.
\begin{enumerate}
\item In $A_r$ take $a_0=\rho+\varpi_r/2$, $b_0=\rho^\vee$.
This excludes exactly the positive roots containing the last
simple root and their negatives. On the other roots the shifted
simple labels are one, so $X$ is trivial. In fact
\[
              \frac{Z_L(q)}{Z_\W(q)}
                      =\prod_{j=1}^r (1-q^j)^{-1},
\]
since the excluded positive roots have heights $1,\ldots,r$.
\item For $B_r,C_r$ use the usual coordinates $e_i$ with
$(e_i|e_i)=1,1/2$ respectively. Write $a_0=\sum_i a_i e_i$ and
$b_i=\pair{e_i}{b_0}$. Choose
\[
\begin{array}{c|cc}
          &a_i& b_i\\ \hline
  B_r&r-i&r-i+1/2\\
  C_r&r-i+1/2&r-i+1 .
\end{array}
\]
The positive integral roots are exactly $e_i\pm e_j$ for $i<j$.
In $B_r$ the degrees of $e_i$ are half-integral, and in $C_r$
the coroot pairings for $2e_i$ are half-integral.
\item In $F_4$ use orthonormal coordinates, with $e_i$
$(1\le i\le4)$ and $e_i\pm e_j$ $(1\le i<j\le4)$ positive. Take $a_0=(7,5,3,1)/2$
and $b_i=\pair{e_i}{b_0}$ given by $(7,3,2,1)$. These $16$
positive roots form the positive system of an integral $B_4$. Every remaining root
$(\pm e_1\pm e_2\pm e_3\pm e_4)/2$ has half-integral degree.
\item In $G_2$ take $\alpha_1$ short and put
$a_0=\varpi_2$, $b_0=\check\varpi_1/3+\check\varpi_2$.
The positive integral roots are $\alpha_2,3\alpha_1+\alpha_2,
3\alpha_1+2\alpha_2$, with degrees $1,2,3$.
\end{enumerate}

\smallskip
\noindent\emph{Examples in types $D$ and $E$.}
Let $\varpi_*$ be the fundamental weight at the trivalent node.
Take $a_0=\rho-\varpi_*$ and $b_0=\rho^\vee$, so that $\Phi=\Delta$
and $X=L_\g(-\varpi_*)$. Its annihilator is the Joseph ideal
and $\mathcal V(J)=\overline{G e_\theta}$ by
\cite[Proposition~6.1 and proof of Theorem~6.1, part~(a)]{Pr}.
We verify that equality holds in \eqref{eq:lowergk}.

Give $X$ the PBW filtration from its highest line. The support of
$\gr X$ has dimension $\operatorname{GKdim}X$ by the Hilbert
polynomial. It lies in $\mathcal V(J)\cap\mathfrak n_+$,
since the positive Borel subalgebra stabilizes the highest
line and its symbols annihilate the cyclic graded module.
Here $\mathfrak n_+$ is the annihilator of the Borel subalgebra
under the invariant form. The orbit of the highest root line
is projective, so its affine cone adds just zero to $G e_\theta$.
By Bruhat decomposition the nonzero part of the intersection
is the union of the orbits $B e_\gamma$ for
$\gamma\in W\theta\cap\Delta_+$, where $B$ is the positive
Borel subgroup. Indeed $B$ stabilizes the highest root line,
the torus gives every nonzero scalar, and $B$ preserves
$\mathfrak n_+$. For each such $\gamma$,
\[
  \dim B e_\gamma=1+|D_\gamma\cap\Delta_+|
       \le 1+\tfrac12|D_\gamma|=h^\vee-1 .
\]
The involution $\beta\mapsto-\gamma-\beta$ of $D_\gamma$
sends its positive members to negative ones. This proves the
upper bound on the support and finishes the examples.
\end{proof}

\begin{corollary}\label{cor:fg}
Let $M\ne0$ be a finitely generated lower-bounded generalized
$\W^k(\g)$-module with finite-dimensional generalized weight
spaces, at irrational level. Then $M$ has finite length. If $e$
is the maximum of the orders in Theorem~\ref{thm:pole} for its
simple factors, then
\[
          \lim_{q\uparrow1}(1-q)^e
                \frac{\mathcal Z_M(q)}{Z_\W(q)}\in(0,\infty).
\]
\end{corollary}
\begin{proof}
Take a finite homogeneous generating set. The weights lie in a
finite union of translates of $\Z_{\ge0}$. Fix a real cutoff
containing all the generators, and induct on the dimension
through this cutoff. In a nonzero module choose a generalized
weight space of least real part. It is killed by the modes of
negative degree and contains a common eigenvector for the
commutative Zhu algebra. This vector generates a quotient of
a Verma module by \cite[Theorem~1.13(a)]{AL}, of finite length
by \cite[Lemma~4.1]{AL}. Factoring out this submodule decreases
the dimension through the cutoff, and the images of the generators
still suffice. This proves the length assertion. Additivity of \eqref{eq:realseries}
along a composition series and positivity of the limits in
Theorem~\ref{thm:pole} give the result.
\end{proof}

\section{Further properties of the graded quotient}\label{app:graded}

\begin{corollary}\label{cor:support}
For $T=T_{\lambda,\cmu}$ as in Theorem~\ref{thm:free}, let $w_0$
be the longest Weyl group element. The nonzero grades of
$T/C_1(T)$ are exactly the integers from zero through
\begin{equation}\label{eq:last}
    \pair{\lambda-w_0\lambda}{\bmu}+\pair{2\rho}{\cmu}.
\end{equation}
The two endpoint spaces are one-dimensional.
\end{corollary}
\begin{proof}
The product in \eqref{eq:polynomial} is the principal
specialization of the dual character. Explicitly,
\begin{equation}\label{eq:dualpol}
 \prod_{\alpha\in\Delta_+}
 \frac{1-q^{\pair{\alpha}{\bmu}}}{1-q^{\htg\alpha}}
 =
 \sum_{\zeta\in\wt\cE_{\cmu}}
     \dim\cE_{\cmu}(\zeta)\,q^{\pair{\rho}{\cmu-\zeta}}.
\end{equation}
Indeed the normalized numerator in the dual Weyl formula, with
$b=\bmu$, is
\[
 \sum_{w\in W}(-1)^{\ell(w)}q^{\pair{\rho}{b-wb}}
 =\sum_{w\in W}(-1)^{\ell(w)}q^{\pair{\rho-w^{-1}\rho}{b}}
 =\prod_{\alpha\in\Delta_+}(1-q^{\pair{\alpha}{b}}).
\]
Use $b=\rho^\vee$ for its denominator.

In each finite-dimensional representation choose a product of
negative simple root vectors taking a highest vector to a nonzero
lowest vector. The simple lowering operators generate the negative nilpotent
Lie algebra, so some such product is nonzero on the highest
line and all intermediate vectors are nonzero. In the dual representation the exponent increases by one
at each step, up to $d=\pair{\rho}{\cmu-w_0\cmu}=\pair{2\rho}{\cmu}$.
In $E_\lambda$ a step at $\alpha_i$ increases the exponent by
$1+\pair{\alpha_i}{\cmu}\le1+d$. Translating the interval
$[0,d]\cap\Z$ by the successive exponents in $E_\lambda$ thus
leaves no gap. The two grading elements are strictly dominant,
so each extremum in either factor occurs only on the highest
or lowest line. This proves the formula and the multiplicities.
\end{proof}

\begin{corollary}\label{cor:fusion}
For any lower-bounded $C_1$-cofinite generalized modules $M,N$
over $\W^k(\g)$ at irrational level,
\[
 \dim\frac{M\boxtimes N}{C_1(M\boxtimes N)}
 =\dim\frac{M}{C_1(M)}\,\dim\frac{N}{C_1(N)} .
\]
\end{corollary}
\begin{proof}
The quotient commutes with finite direct sums, so
Corollary~\ref{cor:cat} reduces the assertion to simple modules.
By \cite[Theorem~6.2]{AL}, the multiplicity of each summand in
their tensor product is the product of the corresponding two
finite-dimensional tensor product multiplicities. Summing
\eqref{eq:dimension} with these multiplicities gives the assertion,
by multiplicativity of the ordinary dimension for each Lie algebra.
\end{proof}

\begin{example}\label{ex:virbasis}
For $\g=\mathfrak{sl}_2$ write $\lambda=u\varpi$ and
$\cmu=v\check\varpi$ in terms of the fundamental weight and
coweight. Formula \eqref{eq:polynomial} becomes
\[
 \frac{1-q^{v+1}}{1-q}\sum_{i=0}^u q^{i(v+1)}
  =1+q+\cdots+q^{(u+1)(v+1)-1}.
\]
For the Virasoro algebra the classes of $L(-1)^j$ applied to
the highest weight vector span the quotient, since every
$L(-n)$ with $n\geq2$ has image in $C_1$. The formula shows
that the first $(u+1)(v+1)$ such classes form a basis.
\end{example}

\subsection{Recovering the graded quotient from large weights}

There is a refinement of the unit interval limit for a simple
$C_1$-cofinite module. A sequence of limits recovers all graded
dimensions of the quotient. Write $v_n=\dim\W_n$ and
$\nabla v_n=v_n-v_{n-1}$, setting $v_n=0$ for $n<0$.

\begin{corollary}\label{cor:moments}
For $T=T_{\lambda,\cmu}$ as in Theorem~\ref{thm:free}, of lowest
weight $h$, put
\[
 m_j(T)=\sum_{l\ge0}\binom lj\dim(T/C_1(T))_{h+l}
                                      \qquad (j\ge0).
\]
Then for each $j\ge0$,
\begin{equation}\label{eq:moment}
 m_j(T)=\lim_{n\to\infty}
   \frac{(-1)^j}{\nabla^j v_n}
   \left(\dim T_{h+n}-\sum_{i<j}(-1)^i m_i(T)\nabla^i v_n\right).
\end{equation}
In particular the first limit gives $\dim T/C_1(T)$, and
\[
 \lim_{n\to\infty}\sqrt{\frac{6n}{\pi^2 r}}\,
       \left(m_0(T)-\frac{\dim T_{h+n}}{v_n}\right)=m_1(T).
\]
\end{corollary}
\begin{proof}
By Theorem~\ref{thm:free}, the Taylor expansion of the quotient
polynomial at one gives
\[
 Z_T(q)=Z_\W(q)\sum_{i\ge0}(-1)^i m_i(T)(1-q)^i .
\]
The sum is finite and multiplication by $1-q$ takes the backward
difference of coefficients. By \eqref{eq:localpoly} applied to the
vacuum numerator times $(1-q)^i$,
\[
           \nabla^i v_n/v_n\sim(\pi^2 r/(6n))^{i/2}.
\]
In particular the denominators in \eqref{eq:moment} are eventually
positive. After subtracting the terms with $i<j$ and dividing
as indicated, each term with $i>j$ tends to zero. This proves
both formulas.
\end{proof}

These limits give the Taylor coefficients through the degree
in \eqref{eq:last}. Equivalently, one can stop at the first zero
since $m_j(T)>0$ up to that degree.

\section{Projected products of intertwining operators}\label{sec:det}

Write $Q(M)=M/C_1(M)$ and $d(M)=\dim Q(M)$. The equality of
dimensions in Corollary~\ref{cor:fusion} has a consequence at each
configuration of distinct points. We use the universal intertwining
operators for $\boxtimes=\boxtimes_{P(1)}$, with the convention
of \cite[Section~1, (1.9)]{AL}.

Let $s\ge2$, let $M_1,\ldots,M_s$ be nonzero objects of the
category in Corollary~\ref{cor:cat}, and set
\[
  N_s=M_s,\qquad N_i=M_i\boxtimes N_{i+1}\quad(1\le i<s),
  \qquad \mathcal Y_i=\mathcal Y_{M_i,N_{i+1}}.
\]
Choose $L(0)$-graded complements $E_i$ of $C_1(M_i)$, and put
$z_s=0$. For $|z_1|>\cdots>|z_{s-1}|>0$ consider
\begin{equation}\label{eq:Fprod}
 F_{\mathbf z}(m_1,\ldots,m_s)=
  \operatorname{pr}\big(
   \mathcal Y_1(m_1,z_1)\cdots\mathcal Y_{s-1}(m_{s-1},z_{s-1})m_s
  \big),
\end{equation}
where $\operatorname{pr}$ projects to $Q(N_1)$. This projection
is defined on the weight completion since the quotient has only
finitely many weights. Each coordinate is paired against a vector
of the contragredient of $N_1$, itself in the category by
Corollary~\ref{cor:cat} and \cite[Theorem~4.8(b)]{AL}. The
$L(0)$-bracket identity on these ordinary
modules rules out logarithms in the individual intertwining
operators. The products converge absolutely and continue analytically along paths of
distinct points by \cite[Proposition~4.1]{Hua}. For one operator
the projection gives a finite sum of powers.

\begin{theorem}\label{thm:det}
Let $\g$ be a finite-dimensional complex simple Lie algebra,
$k\in\C\setminus\Q$ and $\W^k(\g)$ the principal $W$-algebra.
Let $s\ge2$ and let $M_1,\ldots,M_s$ be nonzero lower-bounded
$C_1$-cofinite generalized $\W^k(\g)$-modules.
For every choice of graded complements and every branch at
distinct points $z_1,\ldots,z_s$ with $z_s=0$, the map
\[
      F_{\mathbf z}\big|_{\bigotimes_i E_i}\colon
             \bigotimes_i E_i\longrightarrow Q(N_1)
\]
is an isomorphism. In fixed bases its determinant is a nonzero
constant independent of the points and of the branch.
\end{theorem}

\subsection{Reduction and surjectivity}
For a state $a$, let $a_n^{(i)}$ denote its mode on the $i$th
factor of $\bigotimes_i M_i$. We use the following identity
for $a\in\W_{>0}$ and an arbitrary tensor $m$.
\begin{equation}\label{eq:ward}
 F_{\mathbf z}(a_{-1}^{(i)}m)
  =-\sum_{j\ne i}\sum_{p\ge0}
        \frac{(-1)^p}{(z_j-z_i)^{p+1}}F_{\mathbf z}(a_p^{(j)}m).
\end{equation}
To verify it, insert $Y(a,t)$ on the output, multiply by
$(t-z_i)^{-1}$ and take the residue in the expansion at
$|t|>|z_1|$. It vanishes after projection since the contributing
modes are $a_{-1-l}$ for $l\ge0$. Move the insertion to the right
across the operators in \eqref{eq:Fprod}. The intertwining
operator Jacobi identity at $z_j$ gives the residue in $u$
of $(u+z_j-z_i)^{-1}Y(a,u)m_j$ inserted at that point,
with the rational factor expanded at $u=0$. The last residue
is on $m_s$ at zero. The pole at $j=i$ gives $a_{-1}$ and
the other expansions give the coefficients in \eqref{eq:ward}.
We can perform these operations in the ordered formal expansions.
Each crossing is the difference of the exterior and interior
expansions in the Jacobi identity. The residues at the inputs
are finite by lower truncation. Absolute convergence in the
ordered region, followed by continuation, gives the identity
on every branch.

For homogeneous inputs decompose each vector into a component
in $E_i$ and terms $a_{-1}u$ of the same weight. Each use of
\eqref{eq:ward} lowers the real part of the total weight by
$1+p\ge1$. Thus all values at a fixed point are spanned by
the values on $\bigotimes_i E_i$, by lower boundedness.

Suppose a linear functional on $Q(N_1)$ annihilates this span
at one point on one branch. It then annihilates all derivatives
there on all inputs, since differentiation in $z_i$ inserts
$L(-1)$ on input $i$. It follows by analytic continuation that
it annihilates all products in the ordered region. Consequently
it annihilates their projected coefficients. For this last
step use $z_i=t_1\cdots t_i$ for $1\le i<s$. On homogeneous
inputs each series is a finite sum of complex powers of the
$t_i$ times convergent power series, since all intermediate
modules are finite sums of ordinary simple modules. Exponents
in distinct cosets modulo $\Z^{s-1}$ separate by continuation
around the individual coordinate hyperplanes. Uniqueness of
Laurent coefficients then applies within each coset.

Each universal operator has coefficients spanning its target.
Their span is a submodule by the commutator formula, and the
map to the quotient is zero by universality. This quotient
belongs to the category by semisimplicity. Since the variables
$z_i$ are independent, the coefficients before projection are
the successive modes, with the indices specified separately.
Starting at $\mathcal Y_{s-1}$ and proceeding to the left shows
that they span $N_1$. Thus the functional vanishes. This proves
surjectivity, and Corollary~\ref{cor:fusion} gives equal dimensions.

\subsection{The determinant}
\begin{proof}[Completion of the proof of Theorem~\ref{thm:det}]
Write $F$ for the matrix on the product of homogeneous bases
of the $E_i$.
For each $i<s$, insert $L(-1)$ in slot $i$ and use
\eqref{eq:ward} to reduce to that basis. Make fixed linear
choices of homogeneous decompositions into the complement and
$C_1$-terms. The resulting equations have the form
\[
                \partial_{z_i}F=F A_i(\mathbf z)
\]
with rational matrices $A_i$. We show that every diagonal
entry of $A_i$ is zero.

The insertion of $L(-1)$ raises total weight by one. Each use of
\eqref{eq:ward} lowers it by $1+p$. Thus a term returning to
the same basis tensor must use exactly one reduction with $p=0$.
This reduction starts in slot $i$, the only slot which could
have left its complement. If its state is $a\in\W_d$, the
changes of weight in slots $i$ and $j$ are
\[
                         1-d,\qquad d-1 .
\]
Both must vanish. But $\W_1=0$ by the PBW generators in
Theorem~\ref{thm:free}, so no such term occurs. Consequently
\[
       \partial_{z_i}\log\det F=\operatorname{tr} A_i=0
                          \qquad (1\le i<s).
\]
Invertibility was proved above. Analytic continuation preserves
the nonzero constant on the connected configuration space.
\end{proof}

In particular the differences of the input tensors in
\eqref{eq:ward} span the kernel of $F_{\mathbf z}$. Indeed
modulo their span every tensor reduces to $\bigotimes_i E_i$,
where $F_{\mathbf z}$ is injective.

\subsection{Mean conformal weight}

For a nonzero object $M$ put
\[
             \tau(M)=\frac{\operatorname{tr}_{Q(M)}L(0)}{d(M)}.
\]
\begin{corollary}\label{lem:mean}
For nonzero lower-bounded $C_1$-cofinite generalized modules $M,N$
over a principal $\W^k(\g)$ at irrational level,
\[
            \tau(M\boxtimes N)=\tau(M)+\tau(N).
\]
On a simple object the value is
\begin{equation}\label{eq:mean}
 \tau(T_{\lambda,\cmu})
     =\frac{(\lambda|\lambda+2\rho)}{2\kappa}
       +\frac{\kappa}{2}
          (\nu(\cmu)|\nu(\cmu+2\rho^\vee)).
\end{equation}
\end{corollary}
\begin{proof}
For $s=2$, $M_1=M$, $M_2=N$ the $L(0)$-bracket identity reads
\[
 z\partial_z F=L(0)_{Q(N_1)}F
                 -F\big(L(0)_{E_1}\otimes 1+1\otimes L(0)_{E_2}\big).
\]
Multiply by $F^{-1}$ on the left and take traces. The left
side has trace zero by Theorem~\ref{thm:det}. Divide by
$d(N_1)=d(M)d(N)$ to obtain the first assertion.

By \eqref{eq:polynomial} and \eqref{eq:dualpol} the mean
relative grade $m_1(T)/m_0(T)$ of $Q(T)$ for $T=T_{\lambda,\cmu}$ is
\[
            \pair{\rho}{\cmu}+\pair{\lambda}{\bmu}.
\]
Indeed the mean weights of $E_\lambda$ and $\cE_{\cmu}$
are zero since both Lie algebras are semisimple.
Adding the lowest
conformal weight from \cite[Proposition~1.18(c), (1.23)]{AL}
gives \eqref{eq:mean}.
\end{proof}

\subsection{Associativity and braiding on determinant lines}

Choose graded sections of the quotient maps $M\to Q(M)$.
Write $J_{A,B}(z)$ for the isomorphism of Theorem~\ref{thm:det}
at two points with these sections on the inputs, and write
$J_{A,B}=J_{A,B}(1)$. Thus $J_{A,B}$ maps $Q(A)\otimes Q(B)$
to $Q(A\boxtimes B)$. We take determinants of isomorphisms
as maps on top exterior powers. Let $\mathfrak a$ denote the
associator from the iterate to the product, inverse to the
one in \cite[(1.10)]{AL}. Write $c$ for the braiding and
$\sigma$ for the ordinary flip of tensor factors.

\begin{proposition}\label{prop:detcomp}
On the category of Corollary~\ref{cor:cat}, the determinant of
$J_{A,B}$ is independent of the sections and natural under
isomorphisms of $A,B$. For nonzero objects $A,B,C$ we have
\begin{align*}
 \det\big(Q(\mathfrak a)J_{A\boxtimes B,C}(J_{A,B}\otimes1)\big)
   &=\det\big(J_{A,B\boxtimes C}(1\otimes J_{B,C})\big),\\
 \det\big(Q(c_{A,B})J_{A,B}\big)
   &=\det\big(J_{B,A}\,\sigma\big).
\end{align*}
\end{proposition}
\begin{proof}
Changing the sections adds terms in which at least one vector
lies in $C_1$. Applying \eqref{eq:ward} at that vector reduces
total weight by at least one. Thus in the original basis of
the projected product the change is triangular with diagonal
one, ordering by real part of total weight. Naturality under
isomorphisms follows by transporting sections and using
\cite[Section~1.5(c)]{AL}.

For the first identity consider the projected product at $1,t,0$
and the projected iterate at $1+t,1,0$, with $0<t<1$. In both
expressions the inner separation is $t$ and the outer separation
is $1$. Write $F(t)$ for either matrix, $J_{\rm out}$ for the
outer comparison at $1$ and $J_{\rm in}(t)$ for the inner
comparison tensored with the identity on the remaining factor,
in the appropriate order. We show that
\begin{equation}\label{eq:detcomp}
            \det F(t)=\det\big(J_{\rm out} J_{\rm in}(t)\big).
\end{equation}
Here the inner vector before projection can have components
of smaller weight than its image under the quotient. We keep
track of their contributions.

Put $P$ equal to the inner fusion product. After precomposition
with $J_{\rm in}(t)^{-1}$ the inner operator gives a section
of the projection from the weight completion $\overline P$
to $Q(P)$ of the form
\[
             S(t)=t^{L(0)} S(1)t^{-L(0)|_{Q(P)}}
\]
by the $L(0)$-bracket identity. For a vector of weight $h$ this
is the chosen lift plus terms $t^{h'-h}v_{h'}$ with
$v_{h'}\in C_1(P)$ of weight $h'$. Write $T$ for the sum of
the two weight operators on the domain of $J_{\rm out}$.
Consider
\[
            t^{-T} J_{\rm out}^{-1} F(t)
                            J_{\rm in}(t)^{-1} t^T .
\]
The chosen lifts give the identity matrix. With the remaining
input of weight $p$, each $v_{h'}$ contributes before conjugation
only to rows of weight $p+h'-j$ with integral $j\ge1$,
by \eqref{eq:ward} applied first in its slot. After conjugation
its power is
\[
              h'-h+(p+h)-(p+h'-j)=j .
\]
Hence the conjugated matrix tends to the identity as $t\downarrow0$. The expansions
converge for small $t>0$ by product and iterate convergence
\cite[Section~1.5(b),(f) and Theorem~4.4]{AL}. For each row
and column the conjugation merely shifts powers, and a fixed
$j$ determines $h'$. By Theorem~\ref{thm:det} the determinant
is constant in $t$ for the product. For the iterate this follows
by composing with $Q(\mathfrak a)$ and using the product at
$1+t,1,0$. Hence \eqref{eq:detcomp} holds in both cases.
The two product configurations have equal determinants, proving
the first identity.

For the second identity skew-symmetry
\cite[Section~1.5(d),(e)]{AL} gives
\[
       Q(c_{A,B})J_{A,B}=
          e^{L(-1)}J_{B,A}(e^{\pi i})\,\sigma .
\]
Here $L(-1)$ acts on $Q(B\boxtimes A)$. It preserves the
defining subspace by $[L(-1),a_{-1}]=a_{-2}$ and is nilpotent
on the quotient since it raises weight. Its exponential has
determinant one. Apply Theorem~\ref{thm:det} once more.
\end{proof}

\begin{corollary}\label{cor:braid}
For any ordered list of nonzero objects in Corollary~\ref{cor:cat},
every pure braid acts with determinant one on the $C_1$-quotient
of their fusion product. For $n\ge2$ copies of the same object
$M$ and any braid $\beta$ with permutation $\bar\beta$, the
determinant is
\[
          \operatorname{sgn}(\bar\beta)^{d(M)^{n-2}\binom{d(M)}{2}}.
\]
\end{corollary}
\begin{proof}
Compose the binary comparisons along each bracketing.
Proposition~\ref{prop:detcomp} identifies the determinant of
any reassociation with that of the identity and that of an
exchange with the determinant of the flip. This applies inside
larger bracketings by naturality and
$\det(f\otimes1_E)=(\det f)^{\dim E}$ for an endomorphism $f$.
Thus for a pure braid the resulting permutation on the ordinary
tensor product is the identity. For equal inputs each adjacent
flip has a negative eigenspace of dimension
$d(M)^{n-2}\binom{d(M)}{2}$, proving the formula.
\end{proof}

\section{Zhu bimodules and logarithmic intertwining operators}\label{sec:Zhu}

The $C_1$-quotient also determines the rank of the Frenkel--Zhu
bimodule. We use fusion within the category of
Corollary~\ref{cor:cat} to study this bimodule at \emph{all}
central characters.

\subsection{The two central actions}

Use shifted Harish-Chandra coordinates
\[
 S=\C[\h^*],\qquad Z=S^W=A(\W),\qquad
 \pi(x)=\gamma_{x-\rho}\quad(x\in\h^*).
\]
Thus $\pi(x)(f)=f(x)$ for $f\in Z$. Let $\C_x$ be the corresponding
one-dimensional $Z$-module. In particular $\C_0$ is at the
origin in \emph{shifted} coordinates. The value of $[\omega]$
at $\pi(x)$ is
\begin{equation}\label{eq:centralwt}
              h(x)=h(0)+\frac{(x|x)}{2\kappa}
\end{equation}
by \cite[(1.17)]{AL}.

Fix $T=T_{\lambda,\cmu}$ and write $A(T)$ for its Frenkel--Zhu
bimodule. In the conventions of \cite[Section~2.10]{AL} we take
the quotient by the span of $a\circ u$ and use the two products
\begin{align*}
 a\circ u&=\operatorname{Res}_z\frac{(1+z)^l}{z^2}Y_T(a,z)u,\\
 a*u&=\operatorname{Res}_z\frac{(1+z)^l}{z}Y_T(a,z)u,\qquad
 u*a=\operatorname{Res}_z\frac{(1+z)^{l-1}}{z}Y_T(a,z)u
\end{align*}
for $a\in\W_l$ and $u\in T$. The right fiber at $\pi(x)$ is
the left $Z$-module $A_x=A(T)\otimes_Z\C_x$.

Let $\mathcal D$ consist of the shifts
\begin{equation}\label{eq:shifts}
 \begin{aligned}
 \delta&=\eta-\kappa\nu(\zeta),\qquad
 \eta\in\wt E_\lambda,\quad \zeta\in\wt\cE_{\cmu},\\
 m_\delta&=\dim E_\lambda(\eta)\,\dim\cE_{\cmu}(\zeta).
 \end{aligned}
\end{equation}
Distinct pairs give distinct shifts by irrationality.
Both $\mathcal D$ and the multiplicity function are $W$-invariant.

\begin{theorem}\label{thm:bimod}
For any finite-dimensional complex simple Lie algebra $\g$ and
$k\in\C\setminus\Q$, let $T=T_{\lambda,\cmu}$ be as above.
\begin{enumerate}
\item A homogeneous basis of any graded complement of $C_1(T)$
maps to a basis of $A(T)$ over $Z$ on either side. Both ranks
are $\dim E_\lambda\,\dim\cE_{\cmu}$.
\item For every $x\in\h^*$, the composition factors of $A_x$
are $\C_{x+\delta}$ with multiplicities $m_\delta$, adding the
multiplicities when characters coincide. If these characters
are pairwise distinct then $A_x$ is semisimple.
\item The annihilator of $A(T)$ in $Z\otimes Z$, in the order
left, right, is the vanishing ideal of
\[
       \bigcup_{\delta\in\mathcal D}
       \{(\pi(x+\delta),\pi(x))\mid x\in\h^*\}.
\]
In particular this ideal is radical.
\end{enumerate}
\end{theorem}
\begin{proof}
Each of the two products with $a\in\W_l$, $l>0$, has leading
term $a_{-1}u$ and all its other terms have smaller weight.
Induction on relative grade shows that the proposed basis
generates on both sides. Write $d=d(T)=\sum_\delta m_\delta$
by Theorem~\ref{thm:main}.

Take
\begin{equation}\label{eq:deep}
 x=\lambda'+\rho-\kappa\nu(\check\mu'+\rho^\vee)
\end{equation}
with both sets of simple labels of $\lambda',\check\mu'$
sufficiently large nonnegative integers. Then
\[
 E_\lambda\otimes E_{\lambda'}
   \cong\bigoplus_{\eta\in\wt E_\lambda}
                E_{\lambda'+\eta}^{\,\oplus\dim E_\lambda(\eta)} .
\]
Indeed choose the bound so that every $\lambda'+\eta$ is
dominant. Multiply the alternating Weyl numerator for
$\lambda'$ by the $W$-invariant character of $E_\lambda$
and collect the alternants for $\lambda'+\eta$. The same
argument applies to the dual group. By \cite[Theorem~6.2]{AL}
the space of intertwining operators with inputs $T,T_{\lambda',\check\mu'}$
and target $T_{\lambda'+\eta,\check\mu'+\zeta}$ has dimension
$m_\delta$. The three modules are ordinary and the last two
have one-dimensional lowest spaces. The Frenkel--Zhu bound
\cite[Lemma~2.42]{AL} gives
\begin{equation}\label{eq:deepquot}
             \dim\big(\C_{x+\delta}\otimes_Z A_x\big)
                              \ge m_\delta .
\end{equation}
The left characters are distinct by uniqueness in
Theorem~\ref{thm:main}. Thus $A_x$ maps onto the direct sum of
these quotients by the Chinese remainder theorem, and
$\dim A_x\le d$. Equality holds throughout, so
$A_x\cong\bigoplus_{\delta}\C_{x+\delta}^{\,\oplus m_\delta}$.

The points in \eqref{eq:deep} are Zariski dense, even with
$\check\mu'$ fixed sufficiently large. Any right relation
among the $d$ generators specializes to zero coefficients
on this set. This proves right freeness. For a left fiber
at a point $\pi(y)$ of the same form choose the labels so
large that $y-\delta$ satisfies the bounds just used for
every $\delta$. Use \eqref{eq:deepquot} with $x=y-\delta$ and
the distinct right characters $\pi(y-\delta)$. This gives
left freeness by the same argument.

For $f\in Z$ the characteristic polynomial of its left action
on $A_x$ is given on a dense set, hence everywhere, by
\[
            \prod_{\delta\in\mathcal D}
                      (t-f(x+\delta))^{m_\delta}.
\]
This holds for every $f$, so it gives all the composition factors.
Indeed one can separate any finite set of characters by one
element of $Z$. Also $\prod_{\delta\in\mathcal D}(t-f(x+\delta))$
annihilates the action, since the corresponding matrix identity
holds on the dense set. When the characters are distinct, choose
$f$ separating them. On each of its eigenspaces the same argument
applied to $f+\epsilon g$ for any $g\in Z$ and generic $\epsilon$
shows that $g$ acts by the corresponding scalar. This proves (2).

An element of $Z\otimes Z$ killing the bimodule must vanish on
the indicated pairs by (2). Conversely vanishing there implies
that the action is zero on the semisimple fibers of
\eqref{eq:deep}, hence identically zero by right freeness.
\end{proof}

\subsection{Fibers at Weyl stabilizers}

Fix $x\in\h^*$ and put $H=W_x$. We impose the following
condition on $x$ and the finite set \eqref{eq:shifts}.
\begin{equation}\label{eq:separate}
 w(x+\delta)=x+\delta',\quad
 \delta,\delta'\in\mathcal D,\quad w\in W
              \quad\Longrightarrow\quad w\in H .
\end{equation}
It holds at $x=0$. For any fixed stabilizer $H$ it holds on
a nonempty Zariski open subset of the space fixed by $H$.
Indeed for $w\notin H$ and a fixed pair of shifts, the equality
cuts out a proper affine subspace or the empty set, since $w$
does not fix that space pointwise.

Write $H_\delta=\{w\in H:w\delta=\delta\}$, which equals
$W_{x+\delta}$ by \eqref{eq:separate}. Use a variable $y\in\h^*$
in the definition of the relative coinvariant algebra
\begin{equation}\label{eq:relative}
      C(H,H_\delta)=S^{H_\delta}/(S^H_{>0})S^{H_\delta},
      \qquad S^H_{>0}=\{f\in S^H:f(0)=0\}.
\end{equation}
Define
\[
  l(x,\delta)=
       \#\{\alpha\in\Delta_+:
                (\alpha|x)=0,\ (\alpha|\delta)\ne0\}.
\]

\begin{theorem}\label{thm:fiber}
With the hypotheses of Theorem~\ref{thm:bimod}, let $x$ satisfy
\eqref{eq:separate}. As a left $Z$-module the right fiber is
\begin{equation}\label{eq:atwall}
    A_x\cong\bigoplus_{\delta\in H\backslash\mathcal D}
                     C(H,H_\delta)^{\oplus m_\delta}.
\end{equation}
Here one representative is taken in each orbit. On the summand
indexed by $\delta$, $f\in Z$ acts by multiplication by the
class of $f(x+\delta+y)$. The largest Jordan block of $[\omega]$
on this summand has size $1+l(x,\delta)$ and eigenvalue
$h(x+\delta)$.
\end{theorem}
\begin{proof}
We first describe the two central actions after completing at the
right character. Then we show that the bimodule is free on each
component of the resulting algebra. This second step is needed
to recover the action at a collision from the generic multiplicities.

\smallskip
\noindent\emph{The completed algebra.}
Write $R=\C[[y]]$ for the power series ring at zero in $\h^*$.
The completion of $Z$ at $\pi(x)$ is $R^H$, by
$f\mapsto f(x+y)$. In fact $S$ is finite over $Z$, and completing
$S$ at the extended maximal ideal gives the product of the local
completions at the points in $Wx$. This follows from the Chinese
remainder theorem since the radical of the extended ideal has
a power in that ideal. Taking invariants commutes with completion
by the averaging projection. Invariants of the product are the
$H$-invariants of the factor at $x$.

Let $B$ be the image of $Z\otimes Z$ in the right endomorphisms
of $A(T)$. It is finite and torsion-free over the right copy of
$Z$, of rank $|\mathcal D|$. To check the rank, extend scalars
to the rational function field of $\h^*$ and apply the polynomial
identities of Theorem~\ref{thm:bimod} at the generic point.
Distinct shifts give distinct characters there, since an identity
$w(x+\delta)=x+\delta'$ in $x$ forces $w=1$. The image is the
full algebra of functions on those characters.

Theorem~\ref{thm:bimod}(3) gives a homomorphism of
$R^H$-algebras
\begin{align}
 B\otimes_Z R^H&\longrightarrow
                 \prod_{\delta\in H\backslash\mathcal D} R^{H_\delta},
                   \label{eq:complete}\\
 f\otimes g&\longmapsto
         \big(f(x+\delta+y)g(x+y)\big)_{\delta} .\notag
\end{align}
In the second line $f\otimes g\in Z\otimes Z$ is taken in $B$.
The characters $\pi(x+\delta)$ for the different orbits are
distinct by \eqref{eq:separate}. At each of them the completed
left copy of $Z$ is $R^{H_\delta}$ by the preceding completion
argument. Thus left polynomials realize arbitrary prescribed
jets at these finitely many points simultaneously. More explicitly,
the factors on the right are finite over $R^H$. Modulo the
maximal ideal of $R^H$, a high power of the maximal ideal in
each factor vanishes. Jets to this order suffice, and we can
prescribe them by the Chinese remainder theorem in the left
copy of $Z$. Nakayama's lemma proves surjectivity. The ranks
agree since $R^{H_\delta}$ has rank $[H:H_\delta]$ over $R^H$
by the fixed field theorem. The source is torsion-free, as its
embedding into a free module is preserved by flatness of
completion. Hence \eqref{eq:complete} is an isomorphism.

\smallskip
\noindent\emph{Freeness on each factor.}
The groups $H,H_\delta$ are parabolic reflection subgroups.
For a complex vector its stabilizer fixes its real and imaginary
parts, so is the stabilizer of a generic real linear combination
of them. Conjugate that combination into a closed Weyl chamber.
This also describes their reflecting roots. By the polynomial
invariant theorem for real reflection groups
\cite[Sections~3.5--3.6]{Hum}, $R^H$ and $R^{H_\delta}$ are regular
local rings of dimension $r$. They are completions of the
respective polynomial invariant rings at the origin.

The factor $R^{H_\delta}$ in \eqref{eq:complete} acts on a summand
$P_\delta$ of $A(T)\otimes_Z R^H$. The latter module is free
over $R^H$, so $P_\delta$ is free over this local ring as well.
We give details of why it is free over $R^{H_\delta}$.
A regular system of parameters $u_1,\ldots,u_r$ of $R^H$ is
a regular sequence on $P_\delta$. For $D=R^{H_\delta}$ and
residue field $\C$, the groups
$\operatorname{Tor}^D_j(\C,-)$ vanish for $j>r$ by the Koszul
resolution on parameters of $D$. If
$\operatorname{Tor}^D_1(\C,P_\delta)\ne0$, the exact sequences
of multiplication by each successive $u_i$ on
$P_\delta/(u_1,\ldots,u_{i-1})P_\delta$ give
\[
  \operatorname{Tor}^D_{r+1}
       (\C,P_\delta/(u_1,\ldots,u_r)P_\delta)\ne0.
\]
Indeed multiplication by $u_i$ is zero on these Tor groups,
so the connecting maps are onto. This contradiction proves the
vanishing of the first Tor group. A minimal free presentation
and Nakayama's lemma now give freeness over $D$.

The rank over $D$ is $m_\delta$. In fact after extending from
$R^H$ to the fraction field of $R$, this factor splits into
$[H:H_\delta]$ copies of the field indexed by $H\delta$.
Their characters are $\pi(x+y+w\delta)$ for $w\in H$,
and each has multiplicity $m_\delta$ by the generic computation.
Reducing modulo the maximal ideal of $R^H$ gives
\eqref{eq:atwall}. Completion of \eqref{eq:relative} leaves it
unchanged since its dimension is finite.

\smallskip
\noindent\emph{Jordan blocks.}
For $G=H,H_\delta$ set
\[
   \Delta_G^+=\{\alpha\in\Delta_+:s_\alpha\in G\},
   \qquad D_G(y)=\prod_{\alpha\in\Delta_G^+}(\alpha|y).
\]
The top degree of $C(H,H_\delta)$ is
$|\Delta_H^+|-|\Delta_{H_\delta}^+|=l(x,\delta)$. In detail,
if $d_i(G)$ are the degrees of homogeneous polynomial generators
of $S^G$, the Hilbert series is
\[
           \prod_{i=1}^r
                  \frac{1-q^{d_i(H)}}{1-q^{d_i(H_\delta)}}.
\]
Indeed the generators of $S^H$ are a homogeneous system of
parameters in the polynomial ring $S^{H_\delta}$, hence a
regular sequence. Also $\sum_i(d_i(G)-1)=|\Delta_G^+|$
by the Jacobian formula \cite[Section~3.13]{Hum}.
This proves the top degree assertion.

By \eqref{eq:centralwt} the nilpotent part of $[\omega]$
on this algebra is multiplication by $(\delta|y)/\kappa$,
since $(x|y)$ and $(y|y)$ are positive-degree $H$-invariants.
Put $l=l(x,\delta)$. We verify that $(\delta|y)^l$ survives.
The constant-coefficient operator $f(\partial)$ annihilates
$D_H$ for $f\in S^H_{>0}$, since its result is alternating
and of degree less than $|\Delta_H^+|$. Every alternating
polynomial is divisible by $D_H$. Thus the functional
$g\mapsto \left.g(\partial)D_H\right|_{y=0}$
vanishes on $S^H_{>0}S$. On the other hand,
\begin{align*}
 D_{H_\delta}(\partial)\,\partial_\delta^l D_H\big|_{y=0}
  &= l!\left(\prod_{\alpha\in\Delta_H^+\setminus\Delta_{H_\delta}^+}
                      (\alpha|\delta)\right)
                  D_{H_\delta}(\partial) D_{H_\delta}\big|_{y=0}
       \ne0 .
\end{align*}
Here $\partial_\delta$ differentiates in direction $\delta$.
Only the factors outside $D_{H_\delta}$ can be differentiated
in that direction. The last pairing is positive in real
orthonormal coordinates. This proves the lower bound on the
index, and the top degree gives the upper bound.
\end{proof}

\begin{example}\label{ex:adjoint}
Take $\g=\mathfrak{sl}_3$, $T=T_{\rho,0}$ and $x=0$.
The adjoint weights form two orbits, the zero weight of
multiplicity two and the six roots of multiplicity one.
The first orbit contributes two scalar blocks of eigenvalue
$h(0)$. For the second take $\delta=\rho=(1,0,-1)$.
Using coordinates $y=(a,b,-a-b)$, its summand is
\[
 C(W,1)=\C[a,b]/(a^2+ab+b^2,\,a^2b+ab^2).
\]
Here $[\omega]-h(\rho)$ acts by $(2a+b)/\kappa$. The graded
dimensions are $1,2,2,1$. Multiplication by $2a+b$ sends the
basis $a,b$ to $2a^2+ab,-a^2+ab$, a basis in degree two, and
$(2a+b)^3=6a^2b\ne0$. Thus the two Jordan blocks at $h(\rho)$
have sizes four and two.
\end{example}

\subsection{A second input outside the cofinite category}

For a finite-dimensional $Z$-module $U$ with a single
generalized character let $M(U)$ be the induced module
of \cite[Theorem~1.13(a)]{AL}. Write $U^\vee$ for its vector
space dual with the action transposed through the Zhu
anti-involution, and put
\[
       M(x)=M(\C_x),\qquad M^\vee(U)=D\big(M(U^\vee)\big),
\]
where $D$ is the contragredient functor. Thus $M^\vee(U)$
has lowest space $U$. An intertwining operator in this subsection
may contain logarithms.

\begin{corollary}\label{cor:logZ}
Let $\g,k,T$ be as in Theorem~\ref{thm:bimod}, let $x$ satisfy
\eqref{eq:separate} and take $\delta\in\mathcal D$.
Give $U=C(H,H_\delta)$ the left $Z$-action of
Theorem~\ref{thm:fiber}. There exists an intertwining operator of
type
\[
                       \binom{M^\vee(U)}{T\quad M(x)}
\]
of logarithmic degree exactly $l(x,\delta)$. The two inputs are
ordinary. At $x=0$ the second input is simple and fails to be
$C_1$-cofinite. In particular, with $\lambda=\rho$, $\cmu=0$
and $\delta=\rho$, the degree at $x=0$ is $|\Delta_+|$.
\end{corollary}
\begin{proof}
We use the case $N=0$ of the logarithmic Frenkel--Zhu
isomorphism \cite[Theorems~6.1 and~6.6]{HY}, in the corrected
version. We check its hypotheses. The module $T$ is generated
by its lowest space. Both $M(x)$ and the contragredient of
$M^\vee(U)$ are induced from their lowest spaces. Indeed the
induction in \cite[Theorem~1.13(a)]{AL} has the universal
property of $S_0$ in \cite[Theorem~6.1]{HY}. The PBW basis in
\cite[Theorem~3.14.1 and Section~5.1, (246)--(249)]{Ara}
gives finite-dimensional graded pieces. Concretely, the
ordered monomials of strictly positive degree modes tensored
with the inducing space give the induced module. To see this,
use the PBW ordering with the modes of negative degree last.
These modes kill the inducing space, and the quotient by their
left ideal is free over the right zero-mode algebra $Z$ by the
same PBW ordering. Tensoring with the inducing space gives
the assertion. The nilpotent part
of $L(0)$ commutes with all modes and has index bounded by
its index on the inducing space. The same bound holds on the
contragredient. Each module has weights in one translate
of $\Z_{\ge0}$. For $N=0$ the bimodule in
\cite[Remarks~4.3 and~4.5]{HY} has precisely the products and
quotient used above.

It follows that projection at $z=1$, $\log z=0$, to the
lowest space defines an isomorphism from the stated space
of intertwining operators to $\operatorname{Hom}_Z(A_x,U)$.
Take a projection $\psi$ to one copy of $U$ in
\eqref{eq:atwall} and let $\mathcal Y$ be its preimage.
For $u\in T$ homogeneous and $v_x$ the highest vector of
$M(x)$, the $L(0)$-bracket gives
\[
 \operatorname{pr}_U\mathcal Y(u,z)v_x
   =z^{h(x+\delta)-h(x)-\wt u}
          e^{(\log z)([\omega]-h(x+\delta))}\psi([u]\otimes1).
\]
As $\psi$ is onto, Theorem~\ref{thm:fiber} proves the lower
bound on logarithmic degree. The same bracket on every weight
space gives the upper bound, by the index bound just proved
and semisimplicity of $L(0)$ on both inputs.

For $x=0$, the data are $\Phi=\Delta$ and $a=b=0$ in
Proposition~\ref{prop:numerator}. The finite-type module is
a simple Verma module, so $K_a=1$. Thus $L(\pi(0))$ has the
Verma character, and $M(0)$ is simple. Its character ratio
has pole order $|\Delta_+|$ by \eqref{eq:vac}. Finally $\rho$
is a regular weight, proving the last assertion.
\end{proof}

Let $I$ denote the space of intertwining operators of the
indicated type. At the shifted origin the same calculation gives
\[
 \dim I\binom{D(M(-x'))}{T\quad M(0)}
   =
 \begin{cases}
   m_{x'}& x'\in\mathcal D,\\
   0& x'\notin\mathcal D .
 \end{cases}
\]
Indeed $D(M(-x'))$ has lowest character $\pi(x')$ by
\cite[Theorem~1.14]{AL}. The coinvariant algebra in each
summand of \eqref{eq:atwall} is local, and its quotient by
the left maximal ideal has dimension one by
\eqref{eq:complete}. In rank one a nonzero shift at the origin
gives $C(W,1)=\C[y]/(y^2)$ and a first power of $\log z$ in
Corollary~\ref{cor:logZ}.

\section{Fusion with an induced module}\label{sec:induced}

We now allow the second input to be induced from an arbitrary
finite-dimensional $Z$-module. In particular the lowest weights
of the prospective Verma factors may differ by integers. We group
coefficients at the same limiting weight before specializing the
central character.

Extend $M(U)$ from Appendix~\ref{sec:Zhu} to arbitrary
finite-dimensional $Z$-modules by direct sum over generalized
characters. Write
\[
 \sum_{n\ge0}p_r(n)q^n=\prod_{i\ge1}(1-q^i)^{-r},
 \qquad p_r(a)=0\quad(a\notin\Z_{\ge0}).
\]
We order weights within each coset modulo $\Z$ by
$b'\preceq b$ if $b-b'\in\Z_{\ge0}$. For a generalized module
$B$ let $B_{\preceq b}$ be the submodule generated by all
$B_{[b']}$ with $b'\preceq b$. Define $B_{\prec b}$ by strict
inequality. On a $Z$-module the subscript $[b]$ refers to the
generalized $[\omega]$-eigenspace.

\begin{theorem}\label{thm:induced}
Let $\g$ be a finite-dimensional complex simple Lie algebra,
$k\in\C\setminus\Q$, $T=T_{\lambda,\cmu}$ and $U$ a finite-dimensional
$Z$-module of generalized character $\pi(x)$. The product
$B=T\boxtimes M(U)$ representing logarithmic intertwining
operators into lower-bounded generalized $\W^k(\g)$-modules
exists and has finite length. Its filtration by generating weights
has natural subquotients
\begin{equation}\label{eq:Vermaflag}
 B_{\preceq b}/B_{\prec b}
      \cong M\big((A(T)\otimes_Z U)_{[b]}\big).
\end{equation}
In particular $B$ has a Verma filtration with factors $M(x+\delta)$
of multiplicities $m_\delta\dim U$ for $\delta\in\mathcal D$, with
coincident labels counted additively. Thus
\begin{equation}\label{eq:Verrank}
      \dim B_{[b]}=\dim U\cdot d_b,\qquad
      d_b=\sum_{\delta\in\mathcal D}m_\delta p_r(b-h(x+\delta)).
\end{equation}
The functor $U\mapsto T\boxtimes M(U)$ on finite-dimensional
$Z$-modules is exact.
\end{theorem}

We first prove an upper bound on any image of an intertwining
operator. To attain it, we construct the coefficients over the
completed local ring of $Z$ at $\pi(x)$. The same upper bound
on the closed fiber will give freeness in each weight.

\subsection{Relations at one}

For an intertwining operator $\mathcal Y$ write
$F_b(u,v)$ for the projection to generalized weight $b$ of its value at
$z=1$, $\log z=0$. Write $F$ for the collection of these
projections, with $u\in T$, $v\in M(U)$. For $a\in\W_l$ and
$m,n\in\Z$ we have
\begin{align}
 &\sum_{i\ge0}(-1)^i\binom mi a_{n+m-i}F(u,v)
    -\sum_{i\ge0}(-1)^{m-i}\binom mi F(u,a_{n+i}v)
       \notag\\
 &\hspace{35mm}
    =\sum_{i\ge0}\binom ni F(a_{m+i}u,v).
 \label{eq:prodJac}
\end{align}
This is the Jacobi identity with test $t^n(t-1)^m$.
In a fixed output weight $b$, the first sum uses input
components $F_{b-l+1+n+m-i}$. It is finite by the lower
bound, as are the other sums by truncation.

Conversely, suppose the target is lower bounded with finitely
many weight cosets and uniformly bounded $L(0)$-block sizes.
A family satisfying \eqref{eq:prodJac} recovers an intertwining
operator by
\begin{equation}\label{eq:prodrec}
  \mathcal Y(u,z)v=z^{L(0)}F(z^{-L(0)}u,z^{-L(0)}v).
\end{equation}
Indeed conjugation by dilation restores the powers of $z$ for
the test $t^n(t-z)^m$. These identities for all $m,n$ give
Jacobi coefficientwise. The case $a=\omega$, $m=0$, $n=1$
gives the derivative formula on differentiating
\eqref{eq:prodrec}. The bounds on the three modules give lower truncation and
bounded logarithmic degree in \eqref{eq:prodrec}. The $L(0)$-bracket gives the
same formula for the original $\mathcal Y$.

\begin{lemma}\label{lem:Verupper}
Let $B$ be spanned by the $F_b(u,v)$ for an intertwining
operator as above. There are natural surjections
\[
   (A(T)\otimes_Z U)_{[b]}\longrightarrow
                  B_{[b]}/(B_{\prec b})_{[b]}=:D_b
\]
of $Z$-modules. In particular $\dim B_{[b]}\le d_b\dim U$.
\end{lemma}
\begin{proof}
The span is a submodule by \eqref{eq:prodJac} with $m=0$.
It contains all coefficients by \eqref{eq:prodrec}.
In $B/B_{\prec b}$ the space $D_b$ is killed by all
weight-lowering modes and thus carries a $Z$-action.
Every $v$ is spanned by words of weight-raising modes on $U$
by PBW. Move the first of these modes across $F$ using
$m=0$. The mode on the output acts on a strictly lower
weight, so its contribution to $D_b$ is zero. The other
terms shorten the word. This leaves $v\in U$.

Denote the image in $D_b$ by $\overline F_b$. For
$v\in U$ use $(n,m)=(l,-2),(l,-1),(l-1,-1)$ in
\eqref{eq:prodJac}. This gives, respectively,
\begin{align*}
 \overline F_b(a\circ u,v)&=0,\\
 \overline F_b(a*u,v)&=a_{l-1}\overline F_b(u,v),\\
 \overline F_b(u*a,v)&=\overline F_b(u,a_{l-1}v).
\end{align*}
Indeed only a zero mode can contribute on either outer space.
This proves the surjection, since $[\omega]$ acts with
generalized eigenvalue $b$ on $D_b$.

Now $M(D_b)$ maps onto $B_{\preceq b}/B_{\prec b}$ by
\cite[Theorem~1.13(a)]{AL}. The functor $M$ is exact by
the PBW description in the proof of Corollary~\ref{cor:logZ}.
The right freeness in Theorem~\ref{thm:bimod} and a composition
series of $U$ give the stated multiplicities for the inducing
spaces before taking the surjections. Summing over $b'\preceq b$
proves the bound. There are only finitely many possible nonzero
$D_{b'}$, and the filtration starts at zero in each coset by
lower boundedness.
\end{proof}

\subsection{Generic coefficients}

Put $H=W_x$, $R=\C[[y]]$, $\mathcal O=R^H$ and
$K=\operatorname{Frac}R$ as in the proof of
Theorem~\ref{thm:fiber}. Here we use only the description of
the completed \emph{right} center, valid for all $x$.
Write $M_{\mathcal O}$ for induction from the free rank-one
$\mathcal O$-module on which $f\in Z$ acts by $f(x+y)$.
Likewise let $M_K(x+y+\delta)$ have inducing character
$f\mapsto f(x+y+\delta)$ over $K$. By PBW these modules have
the same monomial bases as over $\C$. The matrices for any
mode between fixed grades have polynomial entries in the
central parameters. Indeed one can first induce from the
right regular module $Z$, using the free right $Z$-basis
described in the proof of Corollary~\ref{cor:logZ}, and then
extend scalars. Since the action on $U$ extends to the completion, we have
$M_{\mathcal O}\otimes_{\mathcal O}U=M(U)$.

For each $\delta\in\mathcal D$ and $j\ge0$ we will use maps
\[
 F_{\delta,j}\colon T\otimes_{\C}M_{\mathcal O}
   \longrightarrow
       M_K(x+y+\delta)(j)^{\oplus m_\delta}
\]
linear over $\mathcal O$, where $(j)$ denotes relative grade.
For each $\delta$ they satisfy \eqref{eq:prodJac} with the
indices read in relative grades. We require their restriction
at $j=0$ on the inducing line, taken together over $\delta$,
to realize a fixed isomorphism
\begin{equation}\label{eq:gensplit}
 A(T)\otimes_Z K
   \xrightarrow{\ \sim\ }
   \bigoplus_{\delta\in\mathcal D}K_{x+y+\delta}^{\oplus m_\delta}
\end{equation}
of left $Z\otimes_\C K$-modules. The right action for extension
of scalars is evaluation at $x+y$. By the polynomial identities
in Theorem~\ref{thm:bimod} this splitting exists already over
$\C(y)$. Indeed the characters are distinct there, so a
separating element gives projections by interpolation.

In PBW bases \eqref{eq:prodJac} and the prescribed lowest
maps form a linear system over $\C(y)$ with finitely many
entries in each row. We prove consistency by specialization.
Off a proper algebraic set, \eqref{eq:gensplit} specializes to
a splitting. Excluding countably many affine hyperplanes also
excludes integral real roots for every target and its dual
parameter. By Proposition~\ref{prop:numerator} the corresponding
Verma modules are simple. Each target is thus the contragredient
of the module induced from its dual lowest space. As in
Corollary~\ref{cor:logZ}, \cite[Theorem~6.6]{HY} gives solutions
at every such point.

No finite linear combination of rows over $\C(y)$ can give
$0=1$, since we can specialize away from its denominators.
Hence the prescribed right sides define a linear functional
on the span of the rows in the free vector space on the
unknowns. Extending it to the whole space solves the system.
Extend scalars to $K$ and restrict the second input to
$M_{\mathcal O}$.

\subsection{Specialization at arbitrary characters}

\begin{proof}[Proof of Theorem~\ref{thm:induced}]
For $b\in\C$ define
\[
 I_b=\{(\delta,j)\in\mathcal D\times\Z_{\ge0}:
                    h(x+\delta)+j=b\}.
\]
Use the \emph{unperturbed} weights in this definition. Form
\begin{align*}
    P_b&=\bigoplus_{(\delta,j)\in I_b}
                   M_K(x+y+\delta)(j)^{\oplus m_\delta},\\
    F_b&=(F_{\delta,j})_{(\delta,j)\in I_b},\qquad
    \mathcal L_b=\operatorname{span}_{\mathcal O}
       \{F_b(u,v):u\in T,\ v\in M_{\mathcal O}\}\ \subset P_b .
\end{align*}
All identities \eqref{eq:prodJac} hold for the grouped maps,
since the shift in weight of a mode is independent of $y$.
Here the relative-grade identities include the zero
projections in negative grades, as they do for the complex
specializations used above.
In particular $\mathcal L=\bigoplus_b\mathcal L_b$ is stable
under every mode by the case $m=0$. We have
\begin{equation}\label{eq:ranklower}
 K\mathcal L_b=P_b,\qquad
 \operatorname{rank}_{\mathcal O}\mathcal L_b\ge\dim_K P_b=d_b.
\end{equation}
Indeed on $P_b$ the eigenvalues $h(x+y+\delta)+j$ are distinct
for different pairs in $I_b$. The difference has a nonzero
linear term in $y$ by \eqref{eq:centralwt}. Polynomial projections
in $L(0)$ over $K$ separate the summands. By
\eqref{eq:gensplit} the span contains their inducing spaces
at $j=0$, which generate all the modules. This proves the
first equality, and extension of scalars gives the inequality.

We next prove that each $\mathcal L_b$ is finite over
$\mathcal O$. Let $W_i$, $1\le i\le r$, be the PBW generators
of $\W$, and write $l_i=\wt W_i$. Fix a finite homogeneous
basis $\mathcal E$ of a complement of $C_1(T)$ and let
$v_0$ generate the inducing line of $M_{\mathcal O}$. We claim
\begin{equation}\label{eq:finiteL}
 \mathcal L_b=
 \sum_{u\in\mathcal E}\mathcal O F_b(u,v_0)
   +\sum_{i=1}^r\sum_{a\ge1}(W_i)_{l_i-1-a}\mathcal L_{b-a}.
\end{equation}
The second sum is finite for fixed $b$. Modulo that sum the
commutator relation reduces the second input to $v_0$ by
induction on the length of a PBW word. On the first input use
\cite[(1.16)]{AL}, which spans $C_1(T)$ by $(W_i)_{-s}u$,
$s\ge1$. In \eqref{eq:prodJac} take $a=W_i$, $n=l_i-1$ and
$m=-s$. All output modes raise weight by at least $s$.
Only the zero mode contributes on $v_0$, with scalar in
$\mathcal O$. The term $(W_i)_{-s}u$ has coefficient one,
and every other term in the first input has smaller weight.
Induction on its relative grade proves \eqref{eq:finiteL}.
Inducting now on $b$ within each coset proves finiteness.

Let $\mathfrak m$ be the maximal ideal of $\mathcal O$.
The polynomial
\[
  \prod_{(\delta,j)\in I_b}\big(X-h(x+y+\delta)-j\big)
\]
has coefficients in $\mathcal O$ since $H$ permutes $I_b$.
It annihilates $L(0)$ on $\mathcal L_b$ and reduces to
$(X-b)^{|I_b|}$. Thus $\mathcal L/\mathfrak m\mathcal L$ is
a lower-bounded generalized module with weights indexed by
$b$ and block sizes bounded by $|\mathcal D|$. All the
module identities descend from the ambient modules over $K$.
In each grade their mode sums truncate by the common lower
bound. The reduced $F_b$ give a spanning intertwining operator
by \eqref{eq:prodrec}, with second input $M(x)$.
Lemma~\ref{lem:Verupper} now gives
\[
 d_b\le \operatorname{rank}_{\mathcal O}\mathcal L_b
    \le\dim_\C\mathcal L_b/\mathfrak m\mathcal L_b\le d_b.
\]
In particular $\mathcal L_b$ is free. Indeed a minimal
surjection $\mathcal O^{d_b}\to\mathcal L_b$ has kernel
of rank zero in a free module over a domain.

Take $B=\mathcal L\otimes_{\mathcal O} U$. If
$\mathfrak m^q U=0$, then $(L(0)-b)^{q|I_b|}$ kills its
$b$-component by the same polynomial. Thus
\eqref{eq:prodrec} again gives a spanning intertwining
operator, now with second input $M(U)$, and
\eqref{eq:Verrank} holds by freeness. Every surjection in the
proof of Lemma~\ref{lem:Verupper} must be an isomorphism,
since a loss in any weight would give a strict inequality
there. This proves \eqref{eq:Vermaflag}, with the isomorphism
induced by $[u]\otimes v\mapsto F_b(u,v)$ modulo $B_{\prec b}$.
Finite length follows from \cite[Lemma~4.1]{AL} for the
Verma factors.

For any other operator with these inputs, take its direct
sum with the one just constructed. The span of the projected
values maps onto $B$, hence isomorphically by
Lemma~\ref{lem:Verupper}. The other projection gives the
required factorization, unique by spanning. For a morphism $f$
of inducing spaces at $\pi(x)$ the product map is $1\otimes f$
by construction and uniqueness. Freeness proves exactness,
and direct sums handle arbitrary finite-dimensional inducing spaces.
\end{proof}

\subsection{A vanishing label}

\begin{corollary}\label{cor:pure}
With the notation of Theorem~\ref{thm:induced} suppose
$\lambda=0$ or $\cmu=0$. At the shifted origin we have
\[
 T_{\lambda,\cmu}\boxtimes M(0)\cong
       \bigoplus_{\delta\in W\backslash\mathcal D}
            M\big(C(W,W_\delta)\big)^{\oplus m_\delta},
\]
with the $Z$-actions of Theorem~\ref{thm:fiber}.
Each displayed induced module is indecomposable, and all its
composition factors are isomorphic to the simple Verma module
$M(\delta)$. The logarithmic degree of the universal operator
is exactly
\[
   \max_{\delta\in\mathcal D}
             \#\{\alpha\in\Delta_+:(\alpha|\delta)\ne0\}.
\]
\end{corollary}
\begin{proof}
A difference $h(\delta)-h(\delta')$ lies in
$\kappa^{-1}\Q$ if $\cmu=0$ and in $\kappa\Q$ if $\lambda=0$.
Thus an integral difference is zero. Each weight coset has at
most one generating weight. Theorem~\ref{thm:induced} therefore
identifies the whole product with $M(A_0)$, giving the formula
by Theorem~\ref{thm:fiber}. When $\cmu=0$, take the
antidominant representative of $\delta$. The finite-type parameters of
Proposition~\ref{prop:numerator} have $b=0$ and $a$ antidominant.
When $\lambda=0$, take $\delta=-\kappa\nu(\zeta)$ with
$\zeta$ dominant, so
$a=0$. In either case $K_a=1$ and the simple quotient has
the full Verma character. Exactness of induction gives the
composition factors.

For $C=C(W,W_\delta)$ the left center acts through the full
multiplication algebra by \eqref{eq:complete}. Thus
$\operatorname{End}_{\W}(M(C))=\operatorname{End}_Z(C)=C$,
since an endomorphism must preserve the lowest space.
This algebra is local. Finally the nilpotent part of $L(0)$
commutes with every mode, so its index is attained on the
inducing space. The two inputs are ordinary, and the projected
values at one span every weight space. The assertion follows
from \eqref{eq:prodrec} and Theorem~\ref{thm:fiber}.
\end{proof}

\subsection{A nonsplit product for the Virasoro algebra}

We give a case with both labels nonzero. The two generating
weights differ by one. The logarithmic degree increases on
passing from their inducing spaces to the product.

\begin{proposition}\label{prop:virlog}
Let $\g=\mathfrak{sl}_2$, $k\in\C\setminus\Q$ and let
$\varpi,\check\varpi$ be the fundamental weight and coweight.
Put $T=T_{\varpi,\check\varpi}$ and $B=T\boxtimes M(0)$.
For $i=0,1$ put $E_i=\C[s]/(s-i)^2$, where $s=[\omega]$
generates the Virasoro Zhu algebra.
Then
\begin{equation}\label{eq:virseq}
        0\longrightarrow M(E_0)\longrightarrow B
               \longrightarrow M(E_1)\longrightarrow0
\end{equation}
is nonsplit, and $B$ is indecomposable. For the nilpotent
part $N$ of $L(0)$ on $B$ we have $N^3=0$, $N^2\ne0$.
The universal intertwining operator has logarithmic degree two.
\end{proposition}
\begin{proof}
Set $a=(\kappa-1)^2/(4\kappa)$. The algebra is Virasoro of
central charge $1-24a$ by \cite[(243)--(244)]{Ara} and the
rank-one PBW basis. The highest vectors $u\in T$ and $v\in M(0)$
have weights $3a$ and $-a$ by \eqref{eq:label} and
\eqref{eq:centralwt}. The shifts are
$\pm(1-\kappa)\varpi$, $\pm(1+\kappa)\varpi$.
Their two orbits have weights $0$ and $1$, respectively.
Each gives the algebra of dual numbers with a single block
by Theorem~\ref{thm:fiber}. The filtration of
Theorem~\ref{thm:induced} is thus \eqref{eq:virseq}.

Use $L_n=L(n)$ and write $F_i(w)=F_i(w,v)$ for the universal
operator. Put $p=F_0(u)$, $q=F_1(u)$. Then $p,Np$ form a basis
of $B_{[0]}$, and $q,Nq$ form a basis modulo $L_{-1}B_{[0]}$
of $B_{[1]}$. To see this and compute the extension, use the
following recurrence for $i=0,1$, $n\ge1$ and homogeneous $w$,
where $F_{-1}=0$.
\begin{align}
 F_i(L_{-n}w)=(-1)^n\big(&(\wt w-na-i-N)F_i(w)\notag\\
                    &+\mathbf1_{n\ge2}L_{-1}F_{i-1}(w)\big).
 \label{eq:virrec}
\end{align}
For $n=1$ this is the derivative formula. For $n\ge2$ use
the test $(t-1)^{1-n}$ for $\omega$ in \eqref{eq:prodJac}.
The modes on the output raise weight by at least $n$ and
vanish in these projections. At zero only $L_{-1},L_0$
contribute. Replace $F_i(w,L_{-1}v)$ by
$L_{-1}F_{i-1}(w)-F_i(L_{-1}w)$ to get \eqref{eq:virrec}.
Thus $p,q$ generate the respective lowest spaces over $\C[N]$
modulo lower generators, since $T$ is spanned by Virasoro descendants
and the maps in Lemma~\ref{lem:Verupper} are onto. This proves
the basis assertions.

The $L_1$-commutator now gives
\[
        L_1 q=(4a+N)p,\qquad
        L_1 L_{-1} B_{[0]}=2N B_{[0]} .
\]
Since $a\ne0$, no lift of the class of $q$ is killed by $L_1$.
This proves nonsplitting. Any idempotent of $B$ preserves the
first submodule in \eqref{eq:virseq}, which is generated by
$B_{[0]}$. Its actions there and on the quotient are each zero
or the identity by the local endomorphism algebras of the
inducing spaces. Different actions would split the sequence.
If both are zero the idempotent has square zero, and the
complementary idempotent treats the remaining case.

To compute $N^2$ use the relation
\[
 \big(L_{-1}^4-(8a+4)L_{-2}L_{-1}^2
   +16a(a+1)L_{-2}^2+(2-8a)L_{-3}L_{-1}-12aL_{-4}\big)u=0.
\]
Indeed, for respective coefficients $1,A,B',C,D$ and
$h=3a$, $c=1-24a$, the coefficients after applying $L_1$
and $L_2$ are, in PBW order by the displayed partitions
$(1^3),(2,1),(3)$ and $(1^2),(2)$,
\begin{align*}
  &4(2h+3)+3A,\quad 2(2h+1)A+6B'+4C,\quad 3B'+2hC+5D,\\
  &36h+24+(4h+8+c/2)A+5C,\qquad 6hA+(8h+8+c)B'+6D .
\end{align*}
All vanish. The vector is singular in the Verma module and
hence zero in $T$. Apply $F_1$ to the relation. In
\eqref{eq:virrec} the coefficients of $L_{-1}p$ for the five
monomials, before multiplication by $1,A,B',C,D$, are
\[
 0,\quad (N-2a)(N-2a-1),\quad 2a-2N+1,\quad 2a-N,\quad 1.
\]
The coefficient of $q$ is obtained by multiplying the first
terms in \eqref{eq:virrec} along each word and summing. This
gives
\[
 N^2(1+N)^2q+\big(2N-(8a+4)N^2\big)L_{-1}p=0 .
\]
Since $N^2p=0$ and $1+N$ is invertible,
\[
                  N^2q=-2L_{-1}Np\ne0.
\]
The last inequality uses the PBW basis of the \emph{submodule}
$M(E_0)$ in \eqref{eq:virseq}. Hence $N^3$ kills $p,q$ and
therefore $B$. The degree assertion follows from
\eqref{eq:prodrec}.
\end{proof}

\section*{Funding}
This research did not receive any specific grant from funding agencies in
the public, commercial, or not-for-profit sectors.

\section*{Declaration of competing interest}
The author declares that there are no known competing financial interests
or personal relationships that could have appeared to influence the work
reported in this paper.

\section*{Declaration of generative AI and AI-assisted technologies in the
manuscript preparation process}
During the preparation of this work, the author used ChatGPT and
Codex (OpenAI) to explore proof strategies, develop and check mathematical
arguments, and draft and edit the manuscript. After using these tools, the
author reviewed and revised the manuscript and takes full responsibility for
its content.

\noindent\textit{Note.} Where listed, arXiv versions determine the numbering of cited results.
\end{document}